\documentclass[11pt]{article}

\usepackage{amssymb}
\usepackage{amsmath}
\usepackage{mathtools}
\usepackage{vmargin}
\usepackage{amsthm}
\numberwithin{equation}{section}

\usepackage{authblk}
\usepackage{hyperref}
\usepackage{orcidlink}
\usepackage{booktabs}
\hypersetup{%
  colorlinks=true,
  linkcolor=blue!50!black,
  citecolor=red!50!black,
  urlcolor=RoyalBlue,
  pdftitle={Parabolicity helps: logistic damping below the parabolic--elliptic threshold prevents blow-up in the three-dimensional fully parabolic Keller--Segel system},
  pdfauthor={Mario Fuest},
  pdfkeywords={},
  bookmarksopen=true,
}

\usepackage{xcolor}
\definecolor{RoyalBlue}{cmyk}{1,0.5,0,0} 

\usepackage[T1]{fontenc}

\setmarginsrb{20mm}{20mm}{20mm}{20mm}{10mm}{10mm}{10mm}{10mm}

\makeatletter
\renewenvironment{proof}[1][\proofname]{\par
  \pushQED{\qed}%
  \normalfont \topsep0\p@\relax
  \trivlist
  \item[\hskip\labelsep\scshape
  #1\@addpunct{.}]\ignorespaces
}{%
  \popQED\endtrivlist\@endpefalse
}
\renewcommand\paragraph{\@startsection{paragraph}{4}{\z@}{1.5ex \@plus .5ex \@minus .2ex}{-1em}{\normalfont\normalsize\bfseries}}
\def\thm@space@setup{\thm@preskip=3\p@ \@plus1\p@ \@minus\p@ \thm@postskip=\z@}
\def\@listI{\leftmargin\leftmargini \parsep 2\p@ \@plus1\p@ \@minus\p@ \topsep \z@ \@plus1\p@ \itemsep \parsep}
\let\@listi\@listI
\makeatother

\theoremstyle{definition}
\newtheorem{defi}{Definition}[section]
\newtheorem{rem}[defi]{Remark}
\theoremstyle{plain}
\newtheorem{tw}[defi]{Theorem}
\newtheorem{lem}[defi]{Lemma}
\newtheorem{prop}[defi]{Proposition}
\newtheorem{cor}[defi]{Corollary}

\newcommand{\eps}{\varepsilon}
\newcommand{\R}{\mathbb{R}}
\newcommand{\mc}[1]{\mathcal{#1}}
\newcommand{\io}{\int_\Omega}
\newcommand{\ibo}{\int_{\partial\Omega}}
\newcommand{\ol}{\overline}
\newcommand{\defs}{\coloneqq}
\newcommand{\ddt}{\frac{\mathrm{d}}{\mathrm{d}t}}
\newcommand{\sym}{\mathbb{R}^{n \times n}_{\mathrm{sym}}}
\newcommand{\tr}{\operatorname{tr}}
\newcommand{\Fu}{F_u}
\newcommand{\Fw}{F_w}
\newcommand{\hu}{\hat \ell}
\newcommand{\pe}{\mathrel{\hphantom{=}}}

\newcommand{\muStar}{0.2205}        
\newcommand{\muOpt}{0.2200}             
\newcommand{\muSimple}{0.3}
\newcommand{\muSix}{0.222}            
\newcommand{\degStar}{10}
\newcommand{\muNoGK}{0.75}            
\newcommand{\tauSmall}{0.03}
\newcommand{\muTauSmall}{0.33}

\title{Parabolicity helps: logistic damping below the parabolic--elliptic \\ threshold prevents blow-up in the three-dimensional \\ fully parabolic Keller--Segel system}
\author[1,2]{Mario Fuest\,\orcidlink{0000-0002-8471-4451}\footnote{E-mail: fuest@ifam.uni-hannover.de}}
\affil[1]{Institut f\"ur Mathematik, Universit\"at Kassel, \protect\\ Heinrich-Plett-Str.\ 40, 34132 Kassel, Germany}
\affil[2]{Leibniz Universit\"at Hannover, Institut f\"ur Angewandte Mathematik, \protect\\ Welfengarten 1, 30167 Hannover, Germany}
\date{\vspace{-2.5em}}

\begin{document}
\maketitle

\begin{abstract}
\setlength{\parindent}{0pt}
\setlength{\parskip}{0.25\baselineskip plus 1pt}
\noindent
We consider the fully parabolic Keller--Segel system with logistic source
\begin{align*}
  \begin{cases}
    u_t = \Delta u - \nabla \cdot (u \nabla v) + \lambda u - \mu u^2, \\
    v_t = \Delta v - v + u
  \end{cases}
\end{align*}
in smooth bounded domains $\Omega \subset \R^3$ with homogeneous Neumann boundary conditions, where $\mu > 0$ and $\lambda \in \R$.
We show that all solutions emanating from suitably regular nonnegative initial data are global in time and bounded
provided that $\mu \ge \muStar$.
For the corresponding parabolic--elliptic system, the condition $\mu > \frac13$ is known to be sufficient
and recent blow-up constructions in $\R^3$ indicate that the constant $\frac13$ cannot be improved there.
Thus, at least as far as this question of global boundedness versus blow-up is concerned, the parabolicity of the second equation has a regularising effect.

The proof relies on a functional of the form $\io F(u, |\nabla v|^2)$, where $F$ is homogeneous of degree $p$ slightly larger than $\frac32$.
Combined with two integration-by-parts identities involving free coefficient functions, the question whether such a functional yields boundedness reduces to a semidefinite feasibility problem in one variable,
which we solve numerically and then verify in exact rational arithmetic.
Under the stronger condition $\mu \ge \muSimple$, which is still less restrictive than $\mu > \frac13$, we also give a proof which can be checked by hand.

\textbf{Mathematics Subject Classification (MSC 2020):} 35K51, 35K55, 35B45, 92C17, 65G20
\end{abstract}

\section{Introduction}\label{sec:intro}
Chemotaxis systems of the form
\begin{align}\label{eq:intro:general}
  \begin{cases}
  u_t = \Delta u - \nabla \cdot \big(u S(u, v) \nabla v\big) + f(u), \\
  \tau v_t = \Delta v - v + u,
  \end{cases}
\end{align}
which describe the partially directed movement of cells (with density $u$) towards higher concentrations of a chemical signal (with concentration $v$) produced by the cells themselves,
have received considerable attention since the seminal work of Keller and Segel (\cite{KellerSegelInitiationSlimeMold1970});
see the surveys \cite{Horstmann1970PresentKeller2003}, \cite{BellomoEtAlMathematicalTheoryKeller2015} and \cite{LankeitWinklerFacingLowRegularity2019}.
A central question is whether the cross-diffusive aggregation term may lead to the formation of singularities,
or whether it is dominated by diffusion and further damping effects so that all solutions remain global and bounded.

As the signal typically diffuses much faster than the cells, the second equation in \eqref{eq:intro:general} is often replaced by its quasi-stationary approximation, that is, $\tau = 0$
(see, e.g., \cite{NagaiBlowupRadiallySymmetric1995} and also \cite{JagerLuckhausExplosionsSolutionsSystem1992}).
The resulting parabolic--elliptic systems allow for a variety of additional tools.
For instance, the identity $\Delta v = v - u$ allows one to express the taxis term $-\nabla \cdot (u \nabla v) = u^2 - uv - \nabla u \cdot \nabla v$ in terms of $u$ to a large extent.
Accordingly, much more is known for $\tau = 0$ than for $\tau > 0$,
and conditions ensuring global existence and boundedness are often less restrictive in the parabolic--elliptic setting.
A prominent example is the system with logarithmic sensitivity $S(u, v) = \frac\chi v$ and $f \equiv 0$ in planar domains:
All solutions are global and bounded for every $\chi > 0$ if $\tau = 0$
(\cite{FujieSenbaGlobalExistenceBoundedness2015}; see also \cite{FujieEtAlBoundednessSolutionsParabolicelliptic2015}),
whereas for $\tau = 1$, global classical solutions are only known to exist if $\chi \le 2$ and $\Omega$ is convex
(\cite{AhnEtAlGlobalWellposednessLogarithmic2021}; see also \cite{WinklerGlobalSolutionsFully2011}, \cite{FujieBoundednessFullyParabolic2015}, \cite{LankeitNewApproachBoundedness2016a}).
Similarly, the three-dimensional chemorepulsion and chemotaxis--consumption systems admit global classical solutions for all suitably regular initial data if $\tau = 0$
(by a straightforward testing procedure and by \cite{FuestEtAlLongtermBehaviourParabolic2021} (for Robin-type boundary conditions for $v$), respectively),
while for $\tau = 1$ and large data, only weak solutions are known to exist (\cite{CieslakEtAlGlobalExistenceConvergence2008}, \cite{TaoWinklerEventualSmoothnessStabilization2012}).
The detection of blow-up is also considerably more involved for $\tau > 0$ than for $\tau = 0$;
see \cite[Section~2.1]{LankeitWinklerFacingLowRegularity2019} for an overview of possible approaches, some of which require $\tau = 0$.

Nonetheless, parabolic--elliptic systems often serve as a guide to what can be expected for their fully parabolic counterparts,
and one may suspect that the lack of corresponding results for $\tau > 0$ is due to the inapplicability of certain techniques rather than to genuinely different behaviour.
On the other hand, the parabolicity of the second equation may also be beneficial.
For the minimal Keller--Segel system in the plane ($S \equiv 1$, $f \equiv 0$, $\Omega = \R^2$), all solutions of the parabolic--elliptic system with mass above $8\pi$ (and finite second moment) blow up in finite time (\cite{BlanchetEtAlTwodimensionalKellerSegelModel2006}),
whereas the fully parabolic system admits global solutions of arbitrarily large mass if $\tau$ is sufficiently large
(\cite{BilerEtAlLargeGlobalSolutions2023}, where also higher dimensions are considered; see also \cite{BilerEtAlLargeMassSelfsimilar2011} for self-similar solutions with mass above $8\pi$).

In the present paper, we observe an even stronger effect of parabolicity for a \emph{fixed} value of $\tau$ and \emph{all} solutions:
For the Keller--Segel system with logistic source in three dimensions, a degradation which is expected to be too weak to prevent blow-up if $\tau = 0$
suffices to ensure global existence and boundedness of all solutions if $\tau = 1$.

\paragraph{Main result.}
We consider the Keller--Segel system with logistic source
\begin{equation}\label{prob}
  \begin{cases}
    u_t = \Delta u - \chi \nabla \cdot (u \nabla v) + \lambda u - \mu u^2  & \text{in } \Omega \times (0, \infty), \\
    \tau v_t = \Delta v - v + u                                           & \text{in } \Omega \times (0, \infty), \\
    \partial_\nu u = \partial_\nu v = 0                                   & \text{on } \partial \Omega \times (0, \infty), \\
    u(\cdot, 0) = u_0,\ v(\cdot, 0) = v_0                                 & \text{in } \Omega,
  \end{cases}
\end{equation}
in a smooth bounded domain $\Omega \subset \R^n$, $n \ge 2$, where $\chi > 0$, $\lambda \in \R$ and $\mu > 0$.
Our results concern the fully parabolic case $\tau > 0$, but for comparison we also refer to the parabolic--elliptic case $\tau = 0$, in which the second initial condition is dropped.
Our main result shows that in the three-dimensional fully parabolic setting, the following condition on the strength of the logistic damping is sufficient to rule out blow-up.
\begin{tw}\label{th:main}
  Let $\Omega \subset \R^3$ be a smooth bounded domain, $\tau = 1$, $\chi > 0$, $\lambda \in \R$ and
  \begin{align}\label{eq:main:cond}
    \mu \ge \muStar \chi.
  \end{align}
  Then for all nonnegative $u_0 \in C^0(\ol \Omega)$ and $v_0 \in W^{1, \infty}(\Omega)$,
  there exists a unique pair of nonnegative functions
  $u, v \in C^0(\ol \Omega \times [0, \infty)) \cap C^{2, 1}(\ol \Omega \times (0, \infty))$ with $v \in \bigcap_{\vartheta > 3} C^0([0, \infty); W^{1, \vartheta}(\Omega))$
  solving \eqref{prob} classically, and this solution is bounded in the sense that $\sup_{t > 0} (\|u(\cdot, t)\|_{L^\infty(\Omega)} + \|v(\cdot, t)\|_{W^{1, \infty}(\Omega)}) < \infty$.
\end{tw}

For the parabolic--elliptic system ($\tau = 0$), on the other hand, Liu, Wang and Zhou (\cite{LiuEtAlFiniteTimeBlowup2025}) recently constructed smooth solutions in $\R^3$ (with second equation $0 = \Delta v + u$) which blow up in finite time for every $\mu \in [0, \frac13 \chi)$.
(For earlier blow-up results for weaker degradation, see
\cite{WinklerBlowupHigherdimensionalChemotaxis2011}, \cite{WinklerFinitetimeBlowupLowdimensional2018}, \cite{BlackEtAlRelaxedParameterConditions2021}, \cite{FuestApproachingOptimalityBlowup2021}.)
Provided that the results from \cite{LiuEtAlFiniteTimeBlowup2025} can be transferred to balls with finite radius (as suggested in \cite[Section~1.2]{LiuEtAlFiniteTimeBlowup2025}),
Theorem~\ref{th:main} shows that the parabolicity of the second equation has a regularising effect:
For $\mu \in [\muStar \chi, \frac13 \chi)$, the chemotaxis system with logistic source \eqref{prob} posed in three-dimensional balls admits blow-up solutions if $\tau = 0$,
while all solutions are global and bounded if $\tau = 1$.
We are not aware of other results of this type in the chemotaxis literature.

In the parabolic--elliptic case, the constant $\frac13 = \frac{n-2}{n}|_{n = 3}$ is also sufficient:
All solutions are global and bounded if $\mu > \frac{n-2}{n} \chi$ (\cite{TelloWinklerChemotaxisSystemLogistic2007})
and at least global if $\mu = \frac{n-2}{n} \chi$ (\cite{KangStevensBlowupGlobalSolutions2016}).
For the fully parabolic system, \eqref{prob} with $\tau > 0$, the situation has been less clear.
In convex domains, all solutions have already been known to be global and bounded if $\mu$ is sufficiently large,
for instance, if $\tau = 1$ and $\mu > \frac n4 \chi$, as then $u + \frac\chi2 |\nabla v|^2$ is a subsolution of a suitable linear heat equation (\cite{WinklerBoundednessHigherdimensionalParabolic2010}),
and the same condition $\mu > \frac n4 \chi$ suffices for all $\tau > 0$ (\cite{JiangExplicitLogisticDamping2026}).
For $n = 3$, $\tau = 1$ and general (possibly nonconvex) domains, previously known explicit conditions are $\mu > 23 \chi$ (\cite{TaoWinklerBoundednessDecayEnforced2015}), $\mu > 20 \chi$ (\cite{LinMuGlobalDynamicsFully2016})
and $\mu > \frac{9}{\sqrt{10} - 2} \chi \approx 7.74 \chi$ (\cite{XiangHowStrongLogistic2018}).
Moreover, conditions of the form $\mu > c \chi$, where $c \ge \frac{n-2}{n}$ depends on a maximal Sobolev regularity constant, have been derived in \cite{ZhengEtAlNewResultGlobal2018}.
To the best of our knowledge, no condition of the form $\mu > c \chi$ with $c < \frac{n-2}{n}$ has been known for any $n \ge 3$ and $\tau > 0$ so far.
Concerning non-existence of global solutions for $\tau = 1$, finite-time blow-up of radially symmetric solutions in balls has very recently been shown for the weaker degradation term $- \mu u^s$ with $s \in [1, \frac{n}{n-1})$ if $n \ge 3$ (\cite{FuestEtAlBlowupFullyParabolic2026a}).
For the quadratic degradation in \eqref{prob}, however, no blow-up result seems to be available for $\tau > 0$.

\paragraph{Idea of the proof.}
A crucial advantage of the fully parabolic setting is that one can aim for a~priori estimates of functionals depending not only on $u$ but also on (derivatives of) $v$,
whose temporal evolution can be computed by means of both equations in \eqref{prob}.
Functionals coupling $u$ and $|\nabla v|^2$ have been used before
(see, for instance, \cite{WinklerBoundednessHigherdimensionalParabolic2010}, \cite{XiangHowStrongLogistic2018}, \cite{MizoguchiSoupletNondegeneracyBlowupPoints2014}, \cite{JiangExplicitLogisticDamping2026}).
Here, we set $w \defs |\nabla v|^2$ and consider
\begin{align*}
  \io F(u, w) \qquad \text{with $F$ homogeneous of degree $p > \tfrac n2$}.
\end{align*}
For $\chi = 1$ (which can be achieved by rescaling), a direct computation (see Lemma~\ref{lm:identity0}) shows
\begin{align}\label{eq:intro:ddt}
  \ddt \io F(u, w) = \io J_0 - \mu \io u^2 F_u(u, w) + (\text{lower-order and boundary terms}),
\end{align}
where
\begin{align*}
  J_0 =
  &\; - F_{uu}(u, w) |\nabla u|^2 - \frac{2\tau + 2}{\tau} F_{uw}(u, w) \nabla u \cdot D^2 v \nabla v - \frac4\tau F_{ww}(u, w) |D^2 v \nabla v|^2 - \frac2\tau F_w(u, w) |D^2 v|^2 \\
  &\; + \Big(\frac2\tau F_w(u, w) - F_u(u, w)\Big) \nabla u \cdot \nabla v - u F_u(u, w) \Delta v
\end{align*}
is a quadratic polynomial in $(\nabla u, D^2 v)$ whose coefficients depend on $u$ and $\nabla v$.
Its first four terms are dissipative (if $F$ is suitably convex and increasing in $w$), while the last two are not.
Treating $\nabla u$ and $D^2 v$ as independent variables, we may hence hope to show that
\begin{align}\label{eq:intro:pointwise}
  J_0 - \mu u^2 F_u(u, w) \le - \eps \big( (\text{dissipation in } \nabla u) + (\text{dissipation in } D^2 v) \big)
\end{align}
holds \emph{pointwise} for some $\eps > 0$;
combined with \eqref{eq:intro:ddt}, this gives an $L^p$-type bound for $u$ and then boundedness.
However, for $n = 3$, \eqref{eq:intro:pointwise} can only hold if $\mu > \frac12 \chi$, whatever $F$ and $\tau > 0$ are (Proposition~\ref{prop:corner}~\ref{it:corner:nogk}).
Numerically, the best condition obtainable in this way (for $\tau = 1$) is $\mu > \muNoGK \chi$, which coincides with the condition $\mu > \frac n4 \chi$ from \cite{WinklerBoundednessHigherdimensionalParabolic2010}.

In order to obtain conditions below $\frac13 \chi$, we exploit that $\nabla u$ and $D^2 v$ are not independent:
Certain expressions in $(u, \nabla v, \nabla u, D^2 v)$ are divergences and hence have vanishing integral (up to boundary terms).
Adding such expressions to $J_0$ does not change $\io J_0$, but may turn a false pointwise inequality \eqref{eq:intro:pointwise} into a true one.
We make use of the identities
\begin{align*}
  \io \nabla \cdot \big( G(u, w) \nabla v \big) = 0
  \quad \text{and} \quad
  \io \nabla \cdot \big( K(u, w) (\Delta v \nabla v - D^2 v \nabla v) \big) = - \frac12 \ibo K(u, w) \partial_\nu w,
\end{align*}
where $G$ and $K$ are arbitrary functions of $(u, w)$, homogeneous of degree $p$ and $p-1$, respectively.
The second integrand does not contain third derivatives of $v$, since $\nabla \cdot (\Delta v \nabla v - D^2 v \nabla v) = (\Delta v)^2 - |D^2 v|^2$.
Adding these integrands replaces $J_0$ by the quadratic polynomial $J$ in \eqref{eq:J} below, which additionally depends on $G$, $K$ and their derivatives.
If a triple $(F, G, K)$ satisfies \eqref{eq:intro:pointwise} with $J_0$ replaced by $J$ and $\mu = \mu_0$ (we then call it \emph{good}; see Definition~\ref{def:good} for the precise condition),
then all solutions of \eqref{prob} are global and bounded for all $\mu \ge \mu_0 \chi$ (Theorem~\ref{th:general}).

Adding divergences with free coefficient functions in order to obtain a pointwise inequality seems to be new in the context of chemotaxis systems, but there are precedents in other areas.
In the calculus of variations, divergences are known as null Lagrangians, as their Euler--Lagrange equations are satisfied by all smooth functions
(see, e.g., \cite[Chapter~1, Section~4]{GiaquintaHildebrandtCalculusVariations2004}, and \cite{BallEtAlNullLagrangiansWeak1981} for null Lagrangians depending on higher derivatives),
and the idea of adding them to an integrand goes back at least to \cite{CaratheodoryUeberVariationsrechnungBei1929}.
Similarly, entropies for higher-order parabolic equations have been found in \cite{JungelMatthesAlgorithmicConstructionEntropies2006}
by adding linear combinations of divergences (similar to those above) such that the resulting integrand is nonnegative.

In Section~\ref{sec:simple}, we give explicit $F$, $G$, $K$ for which this condition can be verified by hand with $\mu_0 = \muSimple$ (Proposition~\ref{prop:simple}),
so that Theorem~\ref{th:main} holds with $\muStar$ replaced by $\muSimple$ (Corollary~\ref{cor:simple}).
As $\muSimple < \frac13$, this already improves on the parabolic--elliptic threshold.
If $\mu \ge 0.33 \chi$, one may even take $K \equiv 0$ (see the end of Section~\ref{sec:simple}).

Next, we systematically explore the limits of this approach.
Every homogeneous function on $[0, \infty)^2$ is determined by a function of the single variable $\theta \defs \frac{u}{u + w} \in [0, 1]$,
and by homogeneity and rotational invariance, the pointwise condition essentially reduces to the positive definiteness of a $4 \times 4$ and a $2 \times 2$ matrix depending on $\theta$ (see Definition~\ref{def:admissible} and Lemma~\ref{lm:pointwise} for the precise statement).
For fixed $\mu_0$, this condition is convex (in fact, a linear matrix inequality) in the functions $f$, $g$, $k$ of $\theta$ determining $F$, $G$ and $K$.
Restricting $f$, $g$, $k$ to polynomials of a fixed degree thus leads to a semidefinite program,
whose numerical solution indicates that the best constant attainable by the method for $n = 3$ and $\tau = 1$ is approximately $\muOpt$ (Section~\ref{sec:cert}).
(We note that semidefinite programs for finding suitable divergences have also been used in \cite{ValmorbidaEtAlStabilityAnalysisClass2016} and \cite{ChernyavskyEtAlConvexRelaxationsIntegral2023} to prove integral inequalities.)
Moreover, if $f$, $g$, $k$ have rational coefficients, the matrix conditions reduce to the positivity of finitely many polynomials on $[0, 1]$, which can be verified rigorously in exact arithmetic.
Doing so for the triple of degree $\degStar$ stated in Lemma~\ref{lm:cert_main} yields Theorem~\ref{th:main}.
In addition, the verification that this triple is good has been formalised in the proof assistant Lean, but not the PDE part of the proof (see Section~\ref{sec:lean}).

In the same way, we obtain rigorous results for other values of $\tau$ and $n$ (Section~\ref{sec:numerics}).
For instance, for $n = 3$, all solutions of \eqref{prob} are global and bounded if $\tau = \tauSmall$ and $\mu \ge \muTauSmall \chi$ (Proposition~\ref{prop:tau}),
and for $\tau = 1$, our conditions are still below the parabolic--elliptic threshold $\frac{n-2}{n} \chi$ for $n \in \{4, 5, 6, 7\}$ (Proposition~\ref{prop:n}).
On the other hand, we also derive lower bounds for the values of $\mu_0$ attainable by our method in Proposition~\ref{prop:corner}:
For $n = 3$, $p \ge \frac32$ and any $\tau > 0$, there is no good triple with $\mu_0 \le \frac15$,
and for $n \ge 8$, $p \ge \frac n2$ and any $\tau > 0$, there is none with $\mu_0 \le \frac{n-2}{n}$.
That is, in higher dimensions, the method cannot improve on the parabolic--elliptic threshold.

\paragraph{Plan of the paper.}
In Section~\ref{sec:prelim}, we collect some preliminaries.
Section~\ref{sec:identity} contains the key identities and the general result (Theorem~\ref{th:general}),
which reduces boundedness to a pointwise inequality.
In Section~\ref{sec:simple}, we verify this inequality by hand for an explicit choice of $F$, $G$, $K$ and thus obtain boundedness for $\mu \ge \muSimple \chi$.
Section~\ref{sec:pointwise} reduces the pointwise inequality to a matrix inequality in one variable,
and in Section~\ref{sec:cert}, we solve the latter numerically for polynomial ansatzes and verify the result in exact arithmetic, which proves Theorem~\ref{th:main}.
In Section~\ref{sec:numerics}, we discuss extensions to other values of $\tau$ and $n$ as well as limitations of the method,
and in Section~\ref{sec:lean}, we describe what has been formalised in Lean.

\section{Preliminaries}\label{sec:prelim}
In all statements concerning \eqref{prob}, we assume
\begin{align}\label{eq:Omega}
  \text{$n \ge 2$ and $\Omega \subset \R^n$ is a smooth bounded domain with outer unit normal $\nu$.}
  \tag{$\Omega$}
\end{align}
We first note that we may assume $\chi = 1$:
If $(u, v)$ solves \eqref{prob}, then $(\chi u, \chi v)$ solves \eqref{prob} with $(\chi, \lambda, \mu, \tau)$ replaced by $(1, \lambda, \frac{\mu}{\chi}, \tau)$.
\emph{Hence, from now on, we assume $\chi = 1$.}

\begin{lem}\label{lm:local_ex}
  Assume \eqref{eq:Omega}, let $\tau > 0$, $\lambda \in \R$, $\mu > 0$, $\vartheta > n$, and let $0 \le u_0 \in C^0(\ol \Omega)$ and $0 \le v_0 \in W^{1, \vartheta}(\Omega)$.
  Then there exist $T_{\max} \in (0, \infty]$ and a unique pair of nonnegative functions $u, v \in C^0(\ol \Omega \times [0, T_{\max})) \cap C^{2, 1}(\ol \Omega \times (0, T_{\max}))$
  with $v \in C^0([0, T_{\max}); W^{1, \vartheta}(\Omega))$ solving \eqref{prob} classically, and such that
  \begin{align}\label{eq:local_ex:ext}
    \text{if } \sup_{t \in (0, T_{\max})} \|u(\cdot, t)\|_{L^s(\Omega)} < \infty \text{ for some } s > \frac n2,
    \text{ then } T_{\max} = \infty \text{ and } \sup_{t > 0} \|u(\cdot, t)\|_{L^\infty(\Omega)} < \infty.
  \end{align}
  In this case, if moreover $v_0 \in W^{1, \infty}(\Omega)$, then also $\sup_{t > 0} \|v(\cdot, t)\|_{W^{1, \infty}(\Omega)} < \infty$.
  If $u_0 \not\equiv 0$, then $u > 0$ in $\ol \Omega \times (0, T_{\max})$.
  Finally, $\nabla v$, $\nabla v_t$, $D^2 v$ and $D^3 v$ are continuous in $\ol \Omega \times (0, T_{\max})$.
\end{lem}
\begin{proof}
  Local existence, uniqueness and nonnegativity, together with the extensibility criterion
  \begin{align*}
    \text{if } T_{\max} < \infty, \text{ then } \limsup_{t \nearrow T_{\max}} \big(\|u(\cdot, t)\|_{L^\infty(\Omega)} + \|v(\cdot, t)\|_{W^{1, \vartheta}(\Omega)}\big) = \infty,
  \end{align*}
  are contained in \cite[Lemma~1.1]{WinklerBoundednessHigherdimensionalParabolic2010} (applied with $f(s) \defs \lambda s - \mu s^2$, which satisfies $f(0) = 0$ and, by Young's inequality, $f(s) \le \frac{\lambda^2}{2\mu} - \frac\mu2 s^2$ for all $s \ge 0$, so that all assumptions on $f$ made in \cite{WinklerBoundednessHigherdimensionalParabolic2010} are fulfilled).
  For $\tau = 1$, \cite[Lemma~3.2]{BellomoEtAlMathematicalTheoryKeller2015} (with $\alpha = 0$ and $\beta = 1$) shows that a bound for $\|u(\cdot, t)\|_{L^s(\Omega)}$ with $s > \frac n2$ implies a bound for $\|u(\cdot, t)\|_{L^\infty(\Omega)} + \|v(\cdot, t)\|_{W^{1, \vartheta}(\Omega)}$, which entails \eqref{eq:local_ex:ext};
  the proof there is based on semigroup estimates, applies to any $\tau > 0$
  and only requires an upper bound for the source term $\lambda u - \mu u^2$, as $u$ is nonnegative.
  If $u$ is bounded and $v_0 \in W^{1, \infty}(\Omega)$, the bound for $\nabla v$ follows from the variation-of-constants formula and the semigroup estimates in \cite[Lemma~1.3~(ii) and (iii)]{WinklerAggregationVsGlobal2010}.
  Positivity of $u$ is a consequence of the strong maximum principle.
  As to the additional regularity of $v$, we fix $0 < t_0 < T < T_{\max}$ and note that $u$ belongs to $C^{2+\alpha, 1+\frac\alpha2}(\ol \Omega \times [\frac{t_0}{2}, T])$ for some $\alpha \in (0, 1)$
  by standard parabolic Schauder theory.
  Applying \cite[Theorem~IV.5.3]{LadyzenskajaEtAlLinearQuasilinearEquations1988} to $\zeta v$ for a smooth cut-off function $\zeta$ in time vanishing near $\frac{t_0}{2}$
  then shows $v \in C^{3+\alpha, \frac{3+\alpha}{2}}(\ol \Omega \times [t_0, T])$.
\end{proof}

\begin{lem}\label{lm:apriori}
  Assume \eqref{eq:Omega}, and let $\tau > 0$, $\lambda \in \R$, $\mu > 0$, $\vartheta > n$ and $u_0$, $v_0$ as in Lemma~\ref{lm:local_ex}.
  Then there is $C > 0$ such that
  \begin{align*}
    \io u(\cdot, t) \le C
    \quad \text{and} \quad
    \io |\nabla v(\cdot, t)|^2 \le C
    \qquad \text{for all $t \in (0, T_{\max})$}.
  \end{align*}
\end{lem}
\begin{proof}
  This is contained in \cite[Lemma~2.1]{WinklerBoundednessHigherdimensionalParabolic2010}.
\end{proof}

We next collect some properties of the function $w \defs |\nabla v|^2$.
\begin{lem}\label{lm:w}
  Assume \eqref{eq:Omega}.
  Then there is $\kappa > 0$, depending only on $\Omega$, with the following property:
  If $(u, v)$ is as in Lemma~\ref{lm:local_ex} with $u_0 \not\equiv 0$, then $w \defs |\nabla v|^2$ satisfies
  \begin{align}\label{eq:w}
    \nabla w = 2 D^2 v \nabla v, \quad
    \Delta w = 2 |D^2 v|^2 + 2 \nabla v \cdot \nabla \Delta v
    \quad \text{and} \quad
    \tau w_t = \Delta w - 2 |D^2 v|^2 - 2 w + 2 \nabla u \cdot \nabla v
  \end{align}
  in $\ol \Omega \times (0, T_{\max})$ as well as
  \begin{align}\label{eq:w:bdry}
    |\partial_\nu w| \le 2 \kappa w
    \qquad \text{on $\partial \Omega \times (0, T_{\max})$}.
  \end{align}
\end{lem}
\begin{proof}
  By Lemma~\ref{lm:local_ex}, all derivatives appearing in \eqref{eq:w} are continuous in $\ol \Omega \times (0, T_{\max})$.
  The first two identities follow from direct computation,
  and the third one from $\tau w_t = 2 \nabla v \cdot \nabla (\tau v_t) = 2 \nabla v \cdot \nabla (\Delta v - v + u)$ and the second one.

  The estimate \eqref{eq:w:bdry} is essentially contained in the proof of \cite[Lemma~5.3]{MatanoAsymptoticBehaviorStability1979}
  (see also \cite[Lemma~4.2]{MizoguchiSoupletNondegeneracyBlowupPoints2014});
  for the reader's convenience, we give the short argument.
  Let $\ol \nu \in C^1(\ol \Omega; \R^n)$ be an extension of $\nu$ and $\kappa \defs \|D\ol \nu\|_{L^\infty(\partial \Omega)}$ (an upper bound for the absolute values of the principal curvatures of $\partial \Omega$),
  and fix $t \in (0, T_{\max})$ and $x_0 \in \partial \Omega$.
  Since $\partial_\nu v = 0$ on $\partial \Omega$, the vector $\zeta \defs \nabla v(x_0, t)$ is tangential to $\partial \Omega$ at $x_0$,
  and the function $\nabla v(\cdot, t) \cdot \ol \nu$ is constant (namely, zero) on $\partial \Omega$.
  Hence, the derivative of this function at $x_0$ in the tangential direction $\zeta$ vanishes, so that the product rule and $\nabla v(x_0, t) = \zeta$ give
  \begin{align*}
    0 = \zeta \cdot \nabla \big( \nabla v \cdot \ol \nu \big)(x_0, t) = \nu(x_0) \cdot D^2 v(x_0, t) \zeta + \zeta \cdot D\ol \nu(x_0) \zeta.
  \end{align*}
  Therefore, $|\partial_\nu w(x_0, t)| = 2 |\nu(x_0) \cdot D^2 v(x_0, t) \zeta| = 2 |\zeta \cdot D\ol \nu(x_0) \zeta| \le 2 \kappa |\zeta|^2 = 2 \kappa w(x_0, t)$.
\end{proof}

The following inequality will allow us to absorb lower-order and boundary terms in Section~\ref{sec:identity}.
\begin{lem}\label{lm:gn}
  Assume \eqref{eq:Omega} and let $s \in (0, 2)$ and $M, \eta > 0$.
  Then there is $C > 0$ such that
  \begin{align*}
    \io \varphi^2 + \ibo \varphi^2 \le \eta \io |\nabla \varphi|^2 + C
    \qquad \text{for all $\varphi \in W^{1, 2}(\Omega)$ with $\io |\varphi|^s \le M$}.
  \end{align*}
\end{lem}
\begin{proof}
  By the Gagliardo--Nirenberg inequality, which also holds for $s \in (0, 1)$ (see \cite[Lemma~2.3]{LiLankeitBoundednessChemotaxisHaptotaxis2016}),
  there are $c_1 > 0$ and $a \in (0, 1)$ such that
  $\|\varphi\|_{L^2(\Omega)} \le c_1 \|\nabla \varphi\|_{L^2(\Omega)}^a \|\varphi\|_{L^s(\Omega)}^{1-a} + c_1 \|\varphi\|_{L^s(\Omega)}$ for all $\varphi \in W^{1, 2}(\Omega)$,
  so that Young's inequality yields $c_2 > 0$ with $\io \varphi^2 \le \frac\eta2 \io |\nabla \varphi|^2 + c_2$ for all $\varphi$ as in the statement.
  Moreover, by the trace embedding $W^{1,1}(\Omega) \hookrightarrow L^1(\partial \Omega)$ and Young's inequality,
  $\ibo \varphi^2 \le c_3 \io |\nabla \varphi^2| + c_3 \io \varphi^2 \le \frac\eta2 \io |\nabla \varphi|^2 + (\frac{2 c_3^2}{\eta} + c_3) \io \varphi^2$ for some $c_3 > 0$,
  and the statement follows from applying the previous estimate once more (with a smaller $\eta$).
\end{proof}

\section{A general boundedness criterion}\label{sec:identity}
In this section, we compute the evolution of $\io F(u, |\nabla v|^2)$, add the integrals of two divergences (which vanish up to boundary terms),
and show that a pointwise inequality for the resulting quadratic polynomial $J$ implies global existence and boundedness (Theorem~\ref{th:general}).
The functions $F$, $G$ and $K$ will be defined on $\mc Q \defs [0, \infty)^2 \setminus \{(0, 0)\}$.
The identities in Lemmata~\ref{lm:identity0}--\ref{lm:identity} below hold for solutions with the following properties:
\begin{align}\label{eq:sol}
  \text{\eqref{eq:Omega} holds, $\tau, \mu > 0$, $\lambda \in \R$, $(u, v)$ and $T_{\max}$ are as in Lemma~\ref{lm:local_ex} with $u_0 \not\equiv 0$, $w \defs |\nabla v|^2$.}
  \tag{S}
\end{align}

We first compute the time derivative of $\io F(u, w)$.
\begin{lem}\label{lm:identity0}
  Assume \eqref{eq:sol} and let $F \in C^2(\mc Q)$.
  Then
  \begin{align}\label{eq:identity0}
    \ddt \io F(u, w)
    &= - \io F_{uu} |\nabla u|^2 - 2 \Big(1 + \frac1\tau\Big) \io F_{uw} \nabla u \cdot D^2 v \nabla v - \frac4\tau \io F_{ww} |D^2 v \nabla v|^2 \notag \\
    &\pe - \frac2\tau \io F_w |D^2 v|^2 + \io \Big(\frac2\tau F_w - F_u\Big) \nabla u \cdot \nabla v - \io u F_u \Delta v \notag \\
    &\pe - \frac2\tau \io w F_w + \lambda \io u F_u - \mu \io u^2 F_u + \frac1\tau \ibo F_w \partial_\nu w
    \qquad \text{in $(0, T_{\max})$},
  \end{align}
  where $F$ and its derivatives are evaluated at $(u, w)$.
\end{lem}
\begin{proof}
  By \eqref{prob} and \eqref{eq:w},
  \begin{align*}
    \ddt \io F(u, w)
    &= \io F_u u_t + \io F_w w_t \\
    &= \io F_u \Delta u - \io F_u \nabla \cdot (u \nabla v) + \lambda \io u F_u - \mu \io u^2 F_u \\
    &\pe + \frac1\tau \io F_w \Delta w - \frac2\tau \io F_w |D^2 v|^2 + \frac2\tau \io F_w \nabla u \cdot \nabla v - \frac2\tau \io w F_w
    \qquad \text{in $(0, T_{\max})$}.
  \end{align*}
  Here, $\nabla \cdot (u \nabla v) = \nabla u \cdot \nabla v + u \Delta v$, and,
  as $\nabla w = 2 D^2 v \nabla v$ by \eqref{eq:w} and $\partial_\nu u = 0$ on $\partial \Omega$, we have in $(0, T_{\max})$
  \begin{align*}
    \io F_u \Delta u
    &= - \io F_{uu} |\nabla u|^2 - 2 \io F_{uw} \nabla u \cdot D^2 v \nabla v
    \qquad \text{and} \\
    \frac1\tau \io F_w \Delta w
    &= \frac1\tau \ibo F_w \partial_\nu w - \frac2\tau \io F_{uw} \nabla u \cdot D^2 v \nabla v - \frac4\tau \io F_{ww} |D^2 v \nabla v|^2.
  \end{align*}
  Combining these identities yields \eqref{eq:identity0}.
\end{proof}

Next, we integrate the divergences of $G(u, w) \nabla v$ and $K(u, w) (\Delta v \nabla v - D^2 v \nabla v)$.
\begin{lem}\label{lm:div}
  Assume \eqref{eq:sol} and let $G, K \in C^1(\mc Q)$.
  Then, in $(0, T_{\max})$,
  \begin{align}
    0 &= \io G \Delta v + \io G_u \nabla u \cdot \nabla v + 2 \io G_w \nabla v \cdot D^2 v \nabla v
    \qquad \text{and} \label{eq:div:G} \\
    - \frac12 \ibo K \partial_\nu w
    &= \io K \big( (\Delta v)^2 - |D^2 v|^2 \big) + \io \big( K_u \nabla u + 2 K_w D^2 v \nabla v \big) \cdot (\Delta v \nabla v - D^2 v \nabla v), \label{eq:div:K}
  \end{align}
  where $G$, $K$ and their derivatives are evaluated at $(u, w)$.
\end{lem}
\begin{proof}
  The identity \eqref{eq:div:G} follows from $\io \nabla \cdot (G \nabla v) = \ibo G \partial_\nu v = 0$ and $\nabla G = G_u \nabla u + 2 G_w D^2 v \nabla v$.
  Similarly, \eqref{eq:div:K} follows from integrating $\nabla \cdot (K (\Delta v \nabla v - D^2 v \nabla v))$,
  since $\nabla \cdot (\Delta v \nabla v - D^2 v \nabla v) = (\nabla \Delta v \cdot \nabla v + (\Delta v)^2) - (\nabla \Delta v \cdot \nabla v + |D^2 v|^2) = (\Delta v)^2 - |D^2 v|^2$
  and $(\Delta v \nabla v - D^2 v \nabla v) \cdot \nu = - \frac12 \partial_\nu w$ on $\partial \Omega$ due to $\partial_\nu v = 0$ and \eqref{eq:w}.
\end{proof}

Adding the right-hand sides of \eqref{eq:div:G} and \eqref{eq:div:K} to \eqref{eq:identity0} leads us to the following quadratic polynomial in $(X, H)$.
Given $\tau > 0$, $F \in C^2(\mc Q)$ and $G, K \in C^1(\mc Q)$, for $u > 0$, $\xi \in \R^n$, $w \defs |\xi|^2$, $X \in \R^n$ and $H \in \sym$, we set
\begin{align}
  J(u, \xi; X, H) \defs
  &\; - F_{uu} |X|^2 - 2 \Big(1 + \frac1\tau\Big) F_{uw} X \cdot H\xi - \frac4\tau F_{ww} |H\xi|^2 - \frac2\tau F_w |H|^2 \notag \\
  &\; + \Big(\frac2\tau F_w - F_u + G_u\Big) X \cdot \xi + (G - u F_u) \tr H + 2 G_w \, \xi \cdot H\xi \notag \\
  &\; + K \big( (\tr H)^2 - |H|^2 \big) + (K_u X + 2 K_w H\xi) \cdot (\tr H \, \xi - H\xi), \label{eq:J}
\end{align}
where $F$, $G$, $K$ and their derivatives are evaluated at $(u, w)$.
\begin{lem}\label{lm:identity}
  Assume \eqref{eq:sol}, let $F \in C^2(\mc Q)$ and $G, K \in C^1(\mc Q)$, and let $J$ be as in \eqref{eq:J}.
  Then
  \begin{align}\label{eq:identity}
    \ddt \io F(u, w)
    &= \io J(u, \nabla v; \nabla u, D^2 v) - \frac2\tau \io w F_w + \lambda \io u F_u - \mu \io u^2 F_u \notag \\
    &\pe + \ibo \Big( \frac1\tau F_w + \frac12 K \Big) \partial_\nu w
    \qquad \text{in $(0, T_{\max})$},
  \end{align}
  where $F$, $K$ and their derivatives are evaluated at $(u, w)$.
\end{lem}
\begin{proof}
  We add \eqref{eq:div:G} and \eqref{eq:div:K} to \eqref{eq:identity0}
  and note that the integrand of the resulting first integral on the right-hand side equals $J(u, \nabla v; \nabla u, D^2 v)$
  (with $X = \nabla u$, $\xi = \nabla v$ and $H = D^2 v$, so that $H\xi = D^2 v \nabla v$ and $\tr H = \Delta v$).
\end{proof}

The integral of $J$ in \eqref{eq:identity} contains all terms of highest order.
The following definition requires that $J - \mu_0 u^2 F_u$ is bounded from above by a negative definite quadratic form in $(X, H)$ and that $F$, $G$, $K$ are homogeneous.
The latter restriction is natural since, up to the lower-order terms $\lambda u$ and $-v$, the first two equations in \eqref{prob} are invariant under the scaling
$(u, v) \mapsto (\sigma u(\sqrt\sigma x, \sigma t), v(\sqrt\sigma x, \sigma t))$, $\sigma > 0$, which multiplies both $u$ and $w = |\nabla v|^2$ by $\sigma$.
\begin{defi}\label{def:good}
  Let $n \ge 2$, $\tau > 0$, $p > 1$ and $\mu_0 > 0$,
  let $F, G \in C^2(\mc Q)$ be homogeneous of degree $p$ and $K \in C^1(\mc Q)$ be homogeneous of degree $p - 1$
  (that is, $F(\sigma u, \sigma w) = \sigma^p F(u, w)$ etc.\ for all $\sigma > 0$ and $(u, w) \in \mc Q$),
  and let $J$ be as in \eqref{eq:J}.
  The triple $(F, G, K)$ is called \emph{$(n, \tau, p, \mu_0)$-good} if $F > 0$ in $\mc Q$ and if there is $\eps > 0$ such that
  \begin{align}\label{eq:good}
    J(u, \xi; X, H) - \mu_0 u^2 F_u(u, w) \le - \eps \left( (u + w)^{p-2} |X|^2 + (u + w)^{p-1} |H|^2 \right)
  \end{align}
  for all $u > 0$, $\xi, X \in \R^n$ and $H \in \sym$, where $w = |\xi|^2$.
\end{defi}

\begin{rem}\label{rem:hom}
  Let $F$, $G$, $K$ and $J$ be as in Definition~\ref{def:good}.
  Since $F$, $G$ and $K$ are homogeneous, their derivatives of order $j$ are homogeneous of degree $p - j$ ($p - 1 - j$ for $K$).
  Checking each term in \eqref{eq:J} individually shows
  \begin{align}\label{eq:J_hom}
    J(u, \xi; X, H) = \sigma^{p+1} J\big(\tfrac u\sigma, \sigma^{-\frac12} \xi; \sigma^{-\frac32} X, \sigma^{-1} H\big)
    \quad \text{and} \quad
    u^2 F_u(u, w) = \sigma^{p+1} \big(\tfrac u\sigma\big)^2 F_u\big(\tfrac u\sigma, \tfrac w\sigma\big)
  \end{align}
  for all $\sigma > 0$, $u > 0$, $\xi, X \in \R^n$, $H \in \sym$ with $w = |\xi|^2$.
  Moreover, $J$ is invariant under rotations, that is, $J(u, R\xi; RX, RHR^T) = J(u, \xi; X, H)$ for all orthogonal $R \in \R^{n \times n}$.
  Hence, in order to verify \eqref{eq:good}, it suffices to consider $\xi = |\xi| e_1 = \sqrt w e_1$ and a normalisation such as $u + w = 1$.
  In order to evaluate $J$ for such $\xi$, it is convenient to split $H \in \sym$ into its components parallel and orthogonal to $\xi$:
  We write $h \defs H_{11}$, $q \defs (H_{12}, \dots, H_{1n}) \in \R^{n-1}$, $T \defs (H_{ij})_{i, j = 2}^n$, $t \defs \tr T$ and $T_0 \defs T - \frac{t}{n-1} I$,
  so that
  \begin{align}
    &\tr H = h + t, \quad
    H\xi = \sqrt w (h, q), \quad
    \tr H\, \xi - H\xi = \sqrt w (t, -q), \quad
    |H\xi|^2 = w (h^2 + |q|^2), \notag \\
    &H\xi \cdot (\tr H\, \xi - H\xi) = w (ht - |q|^2), \quad
    |H|^2 = h^2 + 2 |q|^2 + \tfrac{t^2}{n-1} + |T_0|^2
    \quad \text{and} \notag \\
    &(\tr H)^2 - |H|^2 = 2ht + \tfrac{n-2}{n-1} t^2 - 2|q|^2 - |T_0|^2. \label{eq:coord}
  \end{align}
\end{rem}

The following theorem reduces the question whether a given $\mu$ guarantees boundedness to the existence of a good triple.

\begin{tw}\label{th:general}
  Assume \eqref{eq:Omega}, let $\tau > 0$, $p > \frac n2$ and $\mu_0 > 0$,
  and suppose that there exists an $(n, \tau, p, \mu_0)$-good triple $(F, G, K)$ in the sense of Definition~\ref{def:good}.
  Then for all $\chi > 0$, $\lambda \in \R$ and $\mu \ge \mu_0 \chi$, and all nonnegative $u_0 \in C^0(\ol \Omega)$ and $v_0 \in W^{1, \infty}(\Omega)$,
  there exists a unique pair of nonnegative functions
  $u, v \in C^0(\ol \Omega \times [0, \infty)) \cap C^{2, 1}(\ol \Omega \times (0, \infty))$ with $v \in \bigcap_{\vartheta > n} C^0([0, \infty); W^{1, \vartheta}(\Omega))$
  solving \eqref{prob} classically, and $\sup_{t > 0} (\|u(\cdot, t)\|_{L^\infty(\Omega)} + \|v(\cdot, t)\|_{W^{1, \infty}(\Omega)}) < \infty$.
\end{tw}
\begin{proof}
  As discussed in Section~\ref{sec:prelim}, we may assume $\chi = 1$, and we may also assume $u_0 \not\equiv 0$, as otherwise $u \equiv 0$ and the statement is trivial.
  We fix $\vartheta > n$ and let $(u, v)$ and $T_{\max}$ be as given by Lemma~\ref{lm:local_ex}; by the uniqueness statement there, $(u, v)$ does not depend on $\vartheta$.
  Let $(F, G, K)$ be $(n, \tau, p, \mu_0)$-good, and set $w \defs |\nabla v|^2$.
  Since $F$, $F_u$, $F_w$ and $K$ are continuous and $F$ is positive on the compact set $\{\, (u, w) \in \mc Q \mid u + w = 1 \,\}$, homogeneity yields $c_1, c_2 > 0$ such that for all $(u, w) \in \mc Q$,
  \begin{align}
    c_1 (u + w)^p \le F(u, w) &\le c_2 (u + w)^p, \label{eq:general:bounds} \\
    |w F_w(u, w)| + |u F_u(u, w)| &\le c_2 (u + w)^p
    \qquad \text{and} \label{eq:general:derivs} \\
    \Big| \frac1\tau F_w(u, w) + \frac12 K(u, w) \Big| &\le c_2 (u + w)^{p-1}. \label{eq:general:bdry}
  \end{align}
  Fix $t_0 \in (0, T_{\max})$ and set $y(t) \defs \io F(u(\cdot, t), w(\cdot, t))$ for $t \in [t_0, T_{\max})$.
  Choosing $X = 0$ and $H = 0$ in \eqref{eq:good} shows $F_u \ge 0$ in $(0, \infty) \times [0, \infty)$, so that $- \mu \io u^2 F_u \le - \mu_0 \io u^2 F_u$.
  Hence, by Lemma~\ref{lm:identity}, \eqref{eq:good}, \eqref{eq:general:derivs}, \eqref{eq:general:bdry}, \eqref{eq:w:bdry} and $w \le u + w$, there are $\eps, c_3 > 0$ such that
  \begin{align}\label{eq:general:ode1}
    y' + \eps \io \Phi \le c_3 \io (u + w)^p + c_3 \ibo (u + w)^p
    \qquad \text{in $(t_0, T_{\max})$},
  \end{align}
  where $\Phi \defs (u + w)^{p-2} |\nabla u|^2 + (u + w)^{p-1} |D^2 v|^2$.
  Let $\varphi \defs (u + w)^{\frac p2}$.
  As $\nabla (u + w) = \nabla u + 2 D^2 v \nabla v$ and $|D^2 v \nabla v|^2 \le |D^2 v|^2 w \le |D^2 v|^2 (u + w)$, we have
  \begin{align*}
    |\nabla \varphi|^2
    = \frac{p^2}{4} (u + w)^{p-2} |\nabla (u + w)|^2
    \le \frac{p^2}{2} (u + w)^{p-2} \big(|\nabla u|^2 + 4 |D^2 v|^2 (u + w)\big)
    \le 2p^2 \Phi
  \end{align*}
  in $\Omega \times (t_0, T_{\max})$.
  Then $s \defs \frac{2}{p} \in (0, 2)$ and, by Lemma~\ref{lm:apriori}, there is $c_4 > 0$ with
  \begin{align*}
    \io \varphi^s = \io u + \io |\nabla v|^2 \le c_4
    \qquad \text{in $(t_0, T_{\max})$}.
  \end{align*}
  Therefore, Lemma~\ref{lm:gn} (applied with $\eta \defs \frac{\eps}{2 p^2 (c_2 + c_3)}$) asserts that there is $c_5 > 0$ such that
  \begin{align*}
    (c_2 + c_3) \left( \io (u + w)^p + \ibo (u + w)^p \right) \le \eps \io \Phi + c_5
    \qquad \text{in $(t_0, T_{\max})$}.
  \end{align*}
  Adding $y \le c_2 \io (u + w)^p$ (see \eqref{eq:general:bounds}) to \eqref{eq:general:ode1}, we conclude that
  $y' + y \le c_5$ in $(t_0, T_{\max})$, whence $y \le \max\{y(t_0), c_5\}$ in $(t_0, T_{\max})$.
  By \eqref{eq:general:bounds}, this implies $\sup_{t \in (t_0, T_{\max})} \io u^p(\cdot, t) < \infty$.
  As $u$ is continuous in $\ol \Omega \times [0, t_0]$ and $p > \frac n2$, Lemma~\ref{lm:local_ex} yields $T_{\max} = \infty$ and the asserted bounds for $u$ and $v$.
\end{proof}

\section{A good triple verifiable by hand}\label{sec:simple}
We now give an explicit good triple for $n = 3$ and $\tau = 1$, which yields boundedness for $\mu \ge \muSimple \chi$.
The choice is far from optimal, but the verification of \eqref{eq:good} only requires an explicit sum-of-squares identity and elementary estimates for polynomials in one variable.
The triple is based on functions of the form $F(u, w) = (u + aw)^p$ with $a \in (0, \frac12]$;
for $a = \frac12$, these are powers of the function $u + \frac12 |\nabla v|^2$, which is a subsolution of a suitable linear heat equation if $\mu > \frac n4$ (\cite{WinklerBoundednessHigherdimensionalParabolic2010}).
For such $F$ and suitable $G$ and $K$, we first compute $J$ if $u + aw = 1$ (which suffices by homogeneity),
and then show that it is enough to estimate the resulting expression for a single exponent $p_\star$.
\begin{lem}\label{lm:simple}
  Let $n \ge 2$, $\tau = 1$, $a \in (0, \frac12]$, $\gamma_1, \gamma_2 \in \R$ and $\mu_0 > 0$.
  For $p > 1$ and $(u, w) \in \mc Q$, we set $Y \defs u + aw$ and
  \begin{align*}
    F(u, w) \defs Y^p, \qquad
    G(u, w) \defs (1 - 2a) p u Y^{p-1}
    \quad \text{and} \quad
    K(u, w) \defs (\gamma_1 u + \gamma_2 w) Y^{p-2}.
  \end{align*}
  \begin{enumerate}
    \item\label{it:simple:J}
      Let $p > 1$, $u > 0$, $\xi, X \in \R^n$ and $H \in \sym$ be such that $u + a |\xi|^2 = 1$, and set $Z \defs X + 2a H\xi$.
      Then
      \begin{align}\label{eq:simple:J}
        J(u, \xi; X, H) - \mu_0 u^2 F_u
        &= - p(p-1) |Z|^2 - 2ap \big( |H|^2 + u \tr H \big) + (1 - 2a) p(p-1) u \, Z \cdot \xi \notag \\
        &\pe + K \big( (\tr H)^2 - |H|^2 \big) + \big( \gamma_1 - (2 - p) K \big) Z \cdot (\tr H\, \xi - H\xi) \notag \\
        &\pe + 2 (\gamma_2 - a \gamma_1) H\xi \cdot (\tr H\, \xi - H\xi) - \mu_0 p u^2,
      \end{align}
      where $F_u$ and $K$ are evaluated at $(u, |\xi|^2)$; in particular, $K = \gamma_1 u + \gamma_2 |\xi|^2$.
    \item\label{it:simple:red}
      Suppose that there are $p_\star \in (1, 2)$ and $\eps_0 > 0$ such that for $p = p_\star$,
      the right-hand side of \eqref{eq:simple:J} is at most $- \eps_0 ( |Z|^2 + |H|^2 + u^2 )$
      for all $u > 0$ and $\xi \in \R^n$ with $u + a |\xi|^2 = 1$, all $Z \in \R^n$ and all $H \in \sym$.
      Then $(F, G, K)$ is $(n, 1, p, \mu_0)$-good for all $p \in (1, 2)$ sufficiently close to $p_\star$.
  \end{enumerate}
\end{lem}
\begin{proof}
  \ref{it:simple:J}
  At $(u, |\xi|^2)$, we have $Y = 1$ and hence
  $F_u = p$, $F_w = ap$, $(F_{uu}, F_{uw}, F_{ww}) = p(p-1) (1, a, a^2)$,
  $G_u = (1 - 2a) (p + p(p-1) u)$ and $G_w = (1 - 2a) a p(p-1) u$.
  Inserting this into \eqref{eq:J} (with $\tau = 1$) gives
  \begin{align*}
    J(u, \xi; X, H)
    &= - p(p-1) |X|^2 - 4a p(p-1) X \cdot H\xi - 4a^2 p(p-1) |H\xi|^2 - 2ap |H|^2 \\
    &\pe + \big( 2ap - p + (1 - 2a) (p + p(p-1) u) \big) X \cdot \xi + \big( (1 - 2a) p u - p u \big) \tr H \\
    &\pe + 2 (1 - 2a) a p(p-1) u \, \xi \cdot H\xi + K \big( (\tr H)^2 - |H|^2 \big) + (K_u X + 2 K_w H\xi) \cdot (\tr H\, \xi - H\xi) \\
    &= - p(p-1) |Z|^2 - 2ap \big( |H|^2 + u \tr H \big) + (1 - 2a) p(p-1) u \, Z \cdot \xi \\
    &\pe + K \big( (\tr H)^2 - |H|^2 \big) + \big( K_u Z + 2 (K_w - a K_u) H\xi \big) \cdot (\tr H\, \xi - H\xi).
  \end{align*}
  As $K_u = \gamma_1 - (2 - p) K$ and $K_w = \gamma_2 - (2 - p) a K$, and hence $K_w - a K_u = \gamma_2 - a \gamma_1$, this implies \eqref{eq:simple:J}.

  \ref{it:simple:red}
  If $u > 0$ and $u + a |\xi|^2 = 1$, then $u$, $|\xi|$ and $K = \gamma_1 u + \gamma_2 |\xi|^2$ are bounded.
  Moreover, $p$ enters the right-hand side of \eqref{eq:simple:J} only through the factors $p(p-1)$, $p$ and $2-p$, which are Lipschitz continuous in $p \in (1, 2)$.
  By Young's inequality, the right-hand sides of \eqref{eq:simple:J} for $p$ and for $p_\star$ thus differ by at most $C |p - p_\star| (|Z|^2 + |H|^2 + u^2)$ for some $C > 0$ independent of $p$, $u$, $\xi$, $Z$ and $H$.
  If $C |p - p_\star| \le \frac{\eps_0}{2}$, the left-hand side of \eqref{eq:simple:J} is thus at most $- \frac{\eps_0}{2} (|Z|^2 + |H|^2)$.
  Since $|X|^2 \le 2 |Z|^2 + 8 a^2 |H\xi|^2 \le 2 |Z|^2 + 8a |H|^2$ and $a \le \frac12$, we have $|X|^2 + |H|^2 \le 5 (|Z|^2 + |H|^2)$ and hence
  \begin{align*}
    J(u, \xi; X, H) - \mu_0 u^2 F_u \le - \frac{\eps_0}{10} \big( |X|^2 + |H|^2 \big)
    \qquad \text{if $u + a |\xi|^2 = 1$}.
  \end{align*}
  For arbitrary $u > 0$, $\xi, X \in \R^n$ and $H \in \sym$, \eqref{eq:J_hom} with $\sigma \defs Y = u + a |\xi|^2$ thus gives
  \begin{align*}
    J(u, \xi; X, H) - \mu_0 u^2 F_u \le - \frac{\eps_0}{10} \big( Y^{p-2} |X|^2 + Y^{p-1} |H|^2 \big).
  \end{align*}
  As $a (u + |\xi|^2) \le Y \le u + |\xi|^2$ and $p \in (1, 2)$, this implies \eqref{eq:good} with $\eps \defs \frac{a^{p-1} \eps_0}{10}$.
  The remaining conditions in Definition~\ref{def:good} are evidently fulfilled.
\end{proof}

Let us briefly comment on the structure of \eqref{eq:simple:J}.
For $a = \frac12$ (and hence $G \equiv 0$) and $K \equiv 0$, the right-hand side equals $- p(p-1) |Z|^2 - p (|H|^2 + u \tr H) - \mu_0 p u^2$,
and as $|H|^2 \ge \frac1n (\tr H)^2$ implies $- (|H|^2 + u \tr H) \le \frac n4 u^2$, we recover the condition $\mu > \frac n4$ from \cite{WinklerBoundednessHigherdimensionalParabolic2010}.
There are two ways to improve on this.
First, decreasing $a$ reduces the contribution of $- 2ap (|H|^2 + u \tr H) \le \frac{an}{2} p u^2$, although the term containing $u \, Z \cdot \xi$ then no longer vanishes.
Second, as only the trace of $H$ is multiplied by $u$ in $|H|^2 + u \tr H$, it is helpful to increase the dissipation in $\tr H$ at the expense of that in the trace-free part of $H$.
This is what a negative $K$ achieves, since $(\tr H)^2 - |H|^2 = \frac{n-1}{n} (\tr H)^2 - |H - \frac{\tr H}{n} I|^2$.

For $n = 3$, combining both ideas leads to the following explicit good triple.
\begin{prop}\label{prop:simple}
  There is $p \in (\frac32, 2)$ such that $(F, G, K)$ is $(3, 1, p, \muSimple)$-good, where, with $Y \defs u + \frac w3$,
  \begin{align}\label{eq:simple:FGK}
    F(u, w) \defs Y^p, \qquad
    G(u, w) \defs \frac p3\, u Y^{p-1}
    \qquad \text{and} \qquad
    K(u, w) \defs - \frac15 (2u + w) Y^{p-2}.
  \end{align}
\end{prop}
\begin{proof}
  We apply Lemma~\ref{lm:simple} with $n = 3$, $a = \frac13$, $\gamma_1 = - \frac25$, $\gamma_2 = - \frac15$, $\mu_0 = \frac3{10}$ and $p_\star = \frac32$.
  Let $u > 0$ and $\xi \in \R^3$ with $u + \frac13 |\xi|^2 = 1$, that is, $u \in (0, 1]$ and $|\xi|^2 = 3(1 - u)$, and let $Z \in \R^3$ and $H \in \R^{3 \times 3}_{\mathrm{sym}}$.
  Then $K = - \frac25 u - \frac35 (1 - u) = - \frac{3 - u}{5}$, $\gamma_1 - \frac12 K = - \frac{1 + u}{10}$ and $\gamma_2 - \frac13 \gamma_1 = - \frac1{15}$,
  so that for $p = \frac32$, the right-hand side of \eqref{eq:simple:J} is
  \begin{align*}
    R &\defs - \frac34 |Z|^2 - |H|^2 - u \tr H + \frac u4 Z \cdot \xi - \frac{3 - u}{5} \big( (\tr H)^2 - |H|^2 \big) \\
    &\pe\hphantom{:} - \frac{1 + u}{10} Z \cdot (\tr H\, \xi - H\xi) - \frac2{15} H\xi \cdot (\tr H\, \xi - H\xi) - \frac9{20} u^2.
  \end{align*}
  By Lemma~\ref{lm:simple}~\ref{it:simple:red}, it suffices to find $\eps_0 > 0$, independent of $u$, $\xi$, $Z$ and $H$, such that
  \begin{align}\label{eq:simple:claim}
    R \le - \eps_0 \big( |Z|^2 + |H|^2 + u^2 \big).
  \end{align}

  As $R$ is invariant under simultaneous rotations of $\xi$, $Z$ and $H$, we may assume $\xi = (\sqrt{3(1 - u)}, 0, 0)$.
  As in Remark~\ref{rem:hom}, we decompose $H$ into $h \defs H_{11}$, $q \defs (H_{12}, H_{13})$, $t \defs H_{22} + H_{33}$ and the trace-free part $T_0$ of $(H_{ij})_{i, j = 2}^3$.
  Then \eqref{eq:coord} states that $\tr H = h + t$, $H\xi = |\xi| (h, q)$, $\tr H\, \xi - H\xi = |\xi| (t, -q)$,
  \begin{align*}
    |H|^2 = h^2 + 2 |q|^2 + \frac{t^2}{2} + |T_0|^2
    \quad \text{and} \quad
    (\tr H)^2 - |H|^2 = 2ht + \frac{t^2}{2} - 2 |q|^2 - |T_0|^2.
  \end{align*}
  In particular, the terms of $R$ containing $Z$ are $- \frac34 |Z|^2 + Z \cdot V = - \frac34 |Z - \frac23 V|^2 + \frac13 |V|^2$
  with $V \defs |\xi| \big( \frac u4 - \frac{1+u}{10} t, \frac{1+u}{10} q \big)$.
  First inserting these identities and then collecting terms, we obtain
  \begin{align}\label{eq:simple:sos}
    R
    &= - \frac34 \Big| Z - \frac23 V \Big|^2 + (1 - u) \Big( \Big( \frac u4 - \frac{1+u}{10} t \Big)^2 + \frac{(1+u)^2}{100} |q|^2 \Big)
      - \Big( h^2 + 2 |q|^2 + \frac{t^2}{2} + |T_0|^2 \Big) \notag \\
    &\pe - u (h + t) - \frac{3 - u}{5} \Big( 2ht + \frac{t^2}{2} - 2 |q|^2 - |T_0|^2 \Big) - \frac{2 (1 - u)}{5} \big( ht - |q|^2 \big) - \frac9{20} u^2 \notag \\
    &= - \frac34 \Big| Z - \frac23 V \Big|^2 - \Big( \frac{2 + 4u}{5} - \frac{(1-u)(1+u)^2}{100} \Big) |q|^2 - \frac{2 + u}{5} |T_0|^2 - Q,
  \end{align}
  where, completing the squares first with respect to $h$ and then with respect to $t$,
  \begin{align*}
    Q
    &\defs h^2 + \frac{8 - 4u}{5} ht + \frac{79 - 11u + u^2 + u^3}{100} t^2 + uh + \frac{(21 - u^2) u}{20} t + \frac{31 + 5u}{80} u^2 \\
    &= \Big( h + \frac{4 - 2u}{5} t + \frac u2 \Big)^2 + \frac{d(u)}{100} t^2 + \frac{(5 + 8u - u^2) u}{20} t + \frac{11 + 5u}{80} u^2 \\
    &= \Big( h + \frac{4 - 2u}{5} t + \frac u2 \Big)^2 + \frac{d(u)}{100} \Big( t + \frac{5 (5 + 8u - u^2)}{2 d(u)} u \Big)^2 + \frac{P(u)}{40 d(u)} u^2
  \end{align*}
  with $d(u) \defs 15 + 53 u - 15 u^2 + u^3$ and $P(u) \defs \frac12 \big( (11 + 5u) d(u) - 5 (5 + 8u - u^2)^2 \big) = 20 + 129 u - 85 u^2 + 8 u^3$.

  For $u \in [0, 1]$, we have $15 \le d(u) \le 69$ and $P(u) \ge 20 + (129 - 85u) u \ge 20$, and the coefficient of $|q|^2$ in \eqref{eq:simple:sos} is at most $- \frac25 + \frac4{100} < 0$.
  Hence, there is $c > 0$, independent of $u$, $\xi$, $Z$ and $H$, such that
  \begin{align*}
    - R \ge c \, \bigg( \Big| Z - \frac23 V \Big|^2 + |q|^2 + |T_0|^2 + \Big( h + \frac{4 - 2u}{5} t + \frac u2 \Big)^2 + \Big( t + \frac{5 (5 + 8u - u^2)}{2 d(u)} u \Big)^2 + u^2 \bigg).
  \end{align*}
  As all coefficients herein are bounded, the last two summands control $t^2$, and together with the fourth one also $h^2$.
  Hence, $-R$ controls $|H|^2$ and $|V|^2$ and thus also $|Z|^2$, which shows \eqref{eq:simple:claim}.
\end{proof}

\begin{cor}\label{cor:simple}
  The statement of Theorem~\ref{th:main} holds with $\muStar$ replaced by $\muSimple$.
\end{cor}
\begin{proof}
  This follows from Proposition~\ref{prop:simple} and Theorem~\ref{th:general}.
\end{proof}

We have also checked the computations in the proof of Proposition~\ref{prop:simple} symbolically (\texttt{hand\_proof.py}) and evaluated the full expression \eqref{eq:J} for \eqref{eq:simple:FGK} numerically (\texttt{check\_hand.py}).
For $p = \frac32$, the infimum of all $\mu_0$ for which \eqref{eq:good} holds for this triple is $\frac5{18} \approx 0.278$ (which is the threshold both in the limit $\frac uw \to 0$ and at $w = 0$).

The identity \eqref{eq:div:K}, that is, the function $K$, is not needed in order to go below $\frac13$:
With $Y \defs u + \frac w7$, the triple $\big( Y^p, \frac{5p}{7} u Y^{p-1} - \frac1{10} u^2 Y^{p-2}, 0 \big)$ is $(3, 1, p, 0.33)$-good for some $p \in (\frac32, 2)$,
as can be shown similarly as in the proof of Proposition~\ref{prop:simple}
(see \texttt{hand\_proof.py} and \texttt{check\_hand.py}).
This has also been formally verified in Lean (see Section~\ref{sec:lean}).

The triple in Proposition~\ref{prop:simple} and the one with $K \equiv 0$ above have been found by restricting the semidefinite programming approach of Section~\ref{sec:cert} to $F$ of the form $(u + aw)^p$ and $G$, $K$ in small families
(such as $G = (u + aw)^{p-1} (\alpha_1 u + \alpha_2 w)$ and $K = (u + aw)^{p-2} (\gamma_1 u + \gamma_2 w)$),
and then choosing nearby round parameters for which the resulting inequalities in one variable are simple.
Without these restrictions on $G$ and $K$, the best values attainable with $F = (u + aw)^p$ are given in Table~\ref{tab:families}.
In particular, the choice $a = \frac12$ made in \cite{WinklerBoundednessHigherdimensionalParabolic2010} is not optimal.

\begin{table}[h]
  \centering
  \begin{tabular}{lcccccc}
    \toprule
    $a$ & $\frac18$ & $\frac17$ & $0.175$ & $\frac14$ & $\frac13$ & $\frac12$ \\
    \midrule
    $G$, $K$ optimal & $0.247$ & $0.238$ & $0.233$ & $0.241$ & $0.261$ & $0.315$ \\
    $G$ optimal, $K \equiv 0$ & $0.308$ & $0.316$ & $0.338$ & $0.413$ & $0.514$ & $0.750$ \\
    \bottomrule
  \end{tabular}
  \caption{Approximations of the infimum of all $\mu_0$ for which $((u + aw)^p, G, K)$ is $(3, 1, p, \mu_0)$-good for some $G$, $K$, where $p = \frac32$.
    Computed as described in Section~\ref{sec:cert} (\texttt{faithful.py}), with $\frac{G}{(u + w)^p}$ and $\frac{K}{(u + w)^{p-1}}$ restricted to polynomials of degree $8$ in $\frac{u}{u + w}$.}
  \label{tab:families}
\end{table}

\section{Reduction of the pointwise condition to one variable}\label{sec:pointwise}
Next, we reduce \eqref{eq:good} to a matrix inequality in a single variable $\theta$.
Homogeneous functions are determined by their values on the segment $\{u + w = 1\}$:
For $(u, w) \in \mc Q$, we set $\theta \defs \frac{u}{u + w} \in [0, 1]$.
Then every triple $(F, G, K)$ as in Definition~\ref{def:good} is of the form
\begin{align}\label{eq:FGK}
  F(u, w) = (u + w)^p f(\theta), \qquad
  G(u, w) = (u + w)^p g(\theta), \qquad
  K(u, w) = (u + w)^{p-1} k(\theta),
\end{align}
namely with $f \defs F(\cdot, 1 - \cdot)$, $g \defs G(\cdot, 1 - \cdot) \in C^2([0, 1])$ and $k \defs K(\cdot, 1 - \cdot) \in C^1([0, 1])$;
conversely, for all $f, g \in C^2([0, 1])$ and $k \in C^1([0, 1])$, \eqref{eq:FGK} defines functions $F, G \in C^2(\mc Q)$ and $K \in C^1(\mc Q)$ which are homogeneous of degree $p$, $p$ and $p-1$, respectively.
In Section~\ref{sec:cert}, we will then search for suitable $f$, $g$, $k$ numerically;
for this, but also in order to be able to verify the resulting conditions rigorously, we will choose $f$, $g$ and $k$ to be polynomials (see Remark~\ref{rem:poly}).

For $\theta \in [0, 1]$, we also write $F_u$, $F_w$, \dots, $K_w$ for the values of the corresponding derivatives of the functions in \eqref{eq:FGK} at $(u, w) = (\theta, 1 - \theta)$.
With $' = \frac{\mathrm d}{\mathrm d\theta}$ and $f$, $g$, $k$ and their derivatives evaluated at $\theta$, these are
\begin{align*}
  \Fu &= p f + (1-\theta) f', &
  \Fw &= p f - \theta f', \\
  F_{uu} &= p(p-1) f + 2(p-1)(1-\theta) f' + (1-\theta)^2 f'', &
  F_{ww} &= p(p-1) f - 2(p-1)\theta f' + \theta^2 f'', \\
  F_{uw} &= p(p-1) f + (p-1)(1-2\theta) f' - \theta(1-\theta) f'', \\
  G_u &= p g + (1-\theta) g', &
  G_w &= p g - \theta g', \\
  K_u &= (p-1) k + (1-\theta) k', &
  K_w &= (p-1) k - \theta k'.
\end{align*}
Moreover, we set
\begin{align*}
  \ell_1 \defs \frac2\tau \Fw - \Fu + G_u, \qquad \ell_2 \defs g - \theta \Fu, \qquad \ell_3 \defs G_w = p g - \theta g'.
\end{align*}
Then $\ell_1, \ell_2, \ell_3 \in C^1([0, 1])$, and $\ell_2(0) = g(0)$ as well as $\ell_3(0) = p g(0)$.
Hence, if $g(0) = 0$ and $\ell_1(0) = 0$, the functions $\hu_j \defs \frac{\ell_j}{\theta}$, $j \in \{1, 2, 3\}$, extend continuously to $[0, 1]$;
if $f$, $g$ and $k$ are polynomials, so are $\hu_1$, $\hu_2$ and $\hu_3$.

\begin{defi}\label{def:admissible}
  Let $n \ge 2$, $\tau > 0$, $p > 1$ and $\mu_0 > 0$.
  We call $(f, g, k) \in C^2([0, 1]) \times C^2([0, 1]) \times C^1([0, 1])$ \emph{$(n, \tau, p, \mu_0)$-admissible} if
  \begin{enumerate}
    \item\label{it:adm:f} $f > 0$ in $[0, 1]$,
    \item\label{it:adm:zero} $g(0) = 0$ and $\ell_1(0) = 0$, and
    \item\label{it:adm:pd} for all $\theta \in [0, 1]$, the symmetric matrices $N(\theta)$ and $B(\theta)$ below are positive definite and, if $n \ge 3$, $\beta(\theta) \defs \frac2\tau F_w + K > 0$,
      where $\omega \defs \sqrt{1 - \theta}$, $\hu_1$, $\hu_2$, $\hu_3$ are as above and
      \begin{align*}
        N(\theta) &\defs
        \begin{pmatrix}
          F_{uu} & (1 + \frac1\tau) \omega F_{uw} & - \frac12 \omega K_u & - \frac12 \omega \hu_1 \\
          \cdot & \frac4\tau (1-\theta) F_{ww} + \frac2\tau F_w & - K - (1-\theta) K_w & - \frac12 \hu_2 - (1-\theta) \hu_3 \\
          \cdot & \cdot & \frac{1}{n-1} (\frac2\tau F_w - (n-2) K) & - \frac12 \hu_2 \\
          \cdot & \cdot & \cdot & \mu_0 F_u
        \end{pmatrix}
        \quad \text{and} \\
        B(\theta) &\defs
        \begin{pmatrix}
          F_{uu} & \omega \big( (1 + \frac1\tau) F_{uw} + \frac12 K_u \big) \\
          \cdot & \frac4\tau \big( (1-\theta) F_{ww} + F_w \big) + 2 K + 2 (1-\theta) K_w
        \end{pmatrix}.
      \end{align*}
  \end{enumerate}
\end{defi}

\begin{rem}\label{rem:poly}
  Let $f$, $g$ and $k$ be polynomials.
  Since $\omega$ only appears in the off-diagonal entries of the first row and column of $N$ and $B$, only even powers of $\omega$ appear in the principal minors of $N$ and $B$, so that
  all leading principal minors of $N$ and $B$ are polynomials in $\theta$.
  If $p$, $\tau$, $\mu_0$ and the coefficients of $f, g, k$ are rational, conditions~\ref{it:adm:f} and~\ref{it:adm:pd} in Definition~\ref{def:admissible} thus amount to the positivity of finitely many polynomials with rational coefficients on $[0, 1]$,
  which can be verified rigorously, for instance by means of Sturm sequences.
  Moreover, for fixed $(n, \tau, p, \mu_0)$, the set of admissible triples is convex,
  as $N$, $B$, $\beta$ and the left-hand sides in condition~\ref{it:adm:zero} depend linearly on $(f, g, k)$.
  This is the basis for finding such triples numerically (see Section~\ref{sec:cert}).
  By a \emph{certificate}, we mean an explicit admissible triple of polynomials with rational coefficients (and rational $p$, $\tau$, $\mu_0$).
\end{rem}

\begin{lem}\label{lm:pointwise}
  Let $n \ge 2$, $\tau > 0$, $p > 1$, $\mu_0 > 0$, $f, g \in C^2([0, 1])$ and $k \in C^1([0, 1])$, and let $(F, G, K)$ be as in \eqref{eq:FGK}.
  \begin{enumerate}
    \item\label{it:pointwise:id}
      Let $\theta \in (0, 1]$, $\omega \defs \sqrt{1 - \theta}$, $X \in \R^n$ and $H \in \sym$,
      and let $h$, $q$, $t$ and $T_0$ be as in \eqref{eq:coord} (with $\xi = \omega e_1$) and $x \defs X_1$.
      Then
      \begin{align}
        &\pe J(\theta, \omega e_1; X, H) - \mu_0 \theta^2 F_u \notag \\
        &= - (x, h, t, \theta) N(\theta) (x, h, t, \theta)^T - \sum_{j=2}^n (X_j, q_j) B(\theta) (X_j, q_j)^T - \beta(\theta) |T_0|^2, \label{eq:pointwise:decomp}
      \end{align}
      where $N(\theta)$, $B(\theta)$ and $\beta(\theta)$ are as in Definition~\ref{def:admissible}, with $\hu_j = \frac{\ell_j}{\theta}$ for $j \in \{1, 2, 3\}$.
    \item\label{it:pointwise:good}
      If $(f, g, k)$ is $(n, \tau, p, \mu_0)$-admissible, then $(F, G, K)$ is $(n, \tau, p, \mu_0)$-good.
  \end{enumerate}
\end{lem}
\begin{proof}
  \ref{it:pointwise:id}
  By \eqref{eq:J} and \eqref{eq:coord} with $w = \omega^2$, the left-hand side of \eqref{eq:pointwise:decomp} equals, with $X' \defs (X_2, \dots, X_n)$,
  \begin{align*}
    &\pe - F_{uu} (x^2 + |X'|^2) - 2 \big( 1 + \tfrac1\tau \big) \omega F_{uw} (xh + X' \cdot q) - \tfrac4\tau \omega^2 F_{ww} (h^2 + |q|^2) \\
    &\pe - \tfrac2\tau F_w \big( h^2 + 2 |q|^2 + \tfrac{t^2}{n-1} + |T_0|^2 \big) + \omega \ell_1 x + \ell_2 (h + t) + 2 \omega^2 \ell_3 h \\
    &\pe + K \big( 2ht + \tfrac{n-2}{n-1} t^2 - 2 |q|^2 - |T_0|^2 \big) + \omega K_u (xt - X' \cdot q) + 2 \omega^2 K_w (ht - |q|^2) - \mu_0 \theta^2 F_u.
  \end{align*}
  As $\ell_j = \theta \hu_j$, the terms containing neither $X'$, $q$ nor $T_0$ form a quadratic form in $(x, h, t, \theta)$ with matrix $- N(\theta)$.
  Those with $X'$ or $q$ give the second summand in \eqref{eq:pointwise:decomp} and those with $T_0$ the third one.

  \ref{it:pointwise:good}
  As $f > 0$ in $[0, 1]$, homogeneity implies $F > 0$ in $\mc Q$.
  By Remark~\ref{rem:hom} (homogeneity and rotational invariance of $J$), it suffices to prove \eqref{eq:good} for $u + w = 1$ and $\xi = \omega e_1$ with $\omega = \sqrt{1 - \theta}$, $\theta = u \in (0, 1]$.
  By continuity of $N$, $B$ and $\beta$, compactness of $[0, 1]$ and Definition~\ref{def:admissible}~\ref{it:adm:pd}, there is $\eps_1 > 0$ such that $N \ge \eps_1 I$, $B \ge \eps_1 I$ and (if $n \ge 3$) $\beta \ge \eps_1$ in $[0, 1]$.
  Since $|H|^2 \le 2(h^2 + t^2 + |q|^2 + |T_0|^2)$,
  \eqref{eq:pointwise:decomp} implies \eqref{eq:good} with $\eps \defs \frac{\eps_1}{2}$.
\end{proof}

Conversely, the conditions in Definition~\ref{def:admissible} are close to being necessary for \eqref{eq:good}; at least the following holds.
We use this in Proposition~\ref{prop:corner} to show limitations of the method.
\begin{lem}\label{lm:necessary}
  Let $n \ge 2$, $\tau > 0$, $p > 1$, $\mu_0 > 0$, let $(F, G, K)$ be $(n, \tau, p, \mu_0)$-good and let $f, g \in C^2([0, 1])$ and $k \in C^1([0, 1])$ be as in \eqref{eq:FGK}.
  Then $g(0) = 0$ and $\ell_1(0) = 0$, and there is $\eps > 0$ such that, with $\hu_1$, $\hu_2$ and $\hu_3$ as defined before Definition~\ref{def:admissible},
  the matrix $N(\theta) - \eps \operatorname{diag}(1, 1, \frac1{n-1}, 0)$ is positive semidefinite for all $\theta \in [0, 1]$.
\end{lem}
\begin{proof}
  By Lemma~\ref{lm:pointwise}~\ref{it:pointwise:id}, \eqref{eq:pointwise:decomp} holds for all $\theta \in (0, 1]$, with $\hu_j = \frac{\ell_j}{\theta}$ for $j \in \{1, 2, 3\}$.
  For $\theta \in (0, 1]$ and $(x, h, t) \in \R^3$, choosing $X = x e_1$ and $H = \operatorname{diag}(h, \frac{t}{n-1}, \dots, \frac{t}{n-1})$
  (so that, in the notation of \eqref{eq:coord}, $H_{11} = h$, $\tr T = t$, $q = 0$, $T_0 = 0$ and hence $|H|^2 = h^2 + \frac{t^2}{n-1}$),
  \eqref{eq:good} and \eqref{eq:pointwise:decomp} imply
  $(x, h, t, \theta) N(\theta) (x, h, t, \theta)^T \ge \eps (x^2 + h^2 + \frac{t^2}{n-1})$ with $\eps$ as in Definition~\ref{def:good}.
  Replacing $(x, h, t)$ by $\theta (x, h, t)$ and dividing by $\theta^2$ shows that $N(\theta) - \eps \operatorname{diag}(1, 1, \frac1{n-1}, 0)$ is positive semidefinite for all $\theta \in (0, 1]$
  (as this holds for all vectors with last component $1$ and hence, by homogeneity and continuity, for all vectors).
  In particular, $N$ is positive semidefinite and hence $N_{ij}^2 \le N_{ii} N_{jj}$ in $(0, 1]$.
  As the diagonal entries of $N$ are continuous in $[0, 1]$, $N_{14} = - \frac12 \omega \frac{\ell_1}{\theta}$ and $N_{34} = - \frac12 \frac{\ell_2}{\theta}$ are thus bounded in $(0, 1]$, whence $\ell_1(0) = 0$ and $g(0) = \ell_2(0) = 0$.
  Hence, each $\hu_j$ extends continuously to $[0, 1]$, and the claim for $\theta = 0$ follows.
\end{proof}

\section{Finding and verifying certificates: proof of Theorem~\ref{th:main}}\label{sec:cert}
We obtain certificates in three steps:
We find an approximate admissible triple numerically by solving a semidefinite program, round its coefficients to rational numbers,
and verify the conditions in Definition~\ref{def:admissible} in exact arithmetic.
Only the last step is needed for the proof of Theorem~\ref{th:main}.

For fixed $(n, \tau, p, \mu_0)$, all conditions in Definition~\ref{def:admissible} are linear (in-)equalities or linear matrix inequalities in the coefficients of $(f, g, k)$.
Fixing the degree $d$ of the polynomials, a grid $0 = \theta_1 < \dots < \theta_M = 1$ (clustered at the endpoints) and the normalisation $f(1) = 1$,
we may hence maximise $\delta$ subject to $N(\theta_i) \ge \delta I$, $B(\theta_i) \ge \delta I$, $\beta(\theta_i) \ge \delta$, $f(\theta_i) \ge \delta$ ($i = 1, \dots, M$), $g(0) = 0$ and $\ell_1(0) = 0$,
which is a semidefinite program.
A bisection in $\mu_0$ then approximates the infimum of all $\mu_0$ for which this program has a solution with $\delta > 0$.
We solve the semidefinite programs with the interior-point solver Clarabel (\cite{GoulartChenClarabelInteriorpointSolver2024}) via CVXPY (\cite{DiamondBoydCVXPYPythonembeddedModeling2016}).

As the constraints are only imposed at the grid points, the grid should resolve the behaviour near $\theta = 0$,
where the condition is essentially also necessary for \eqref{eq:good} (see Lemma~\ref{lm:necessary}); we simply include $\theta = 0$ in the grid.
Moreover, for numerical stability, we expand $f$, $g$, $k$ in Chebyshev polynomials (instead of monomials) on $[0, 1]$ and compute $\hu_1$, $\hu_2$ and $\hu_3$ as exact polynomial quotients.

For $n = 3$, $\tau = 1$ and the limiting exponent $p = \frac32$ (larger $p$ yield larger values), the values obtained in this way stabilise near $\muOpt$ as $d$ increases.
Since every admissible triple can be approximated by admissible triples of polynomials,
this suggests that $\muOpt$ is essentially the best value attainable by the method;
see Section~\ref{sec:numerics} for other values of $\tau$ and $n$ and for a rigorous lower bound.

The numerical solution does not yet prove anything, as it satisfies the conditions only approximately and only at the grid points.
We therefore round its coefficients to rational numbers in such a way that condition~\ref{it:adm:zero} in Definition~\ref{def:admissible} holds exactly,
and then verify conditions~\ref{it:adm:f} and~\ref{it:adm:pd} for all $\theta \in [0, 1]$ in exact rational arithmetic:
By Sylvester's criterion and Remark~\ref{rem:poly}, they amount to the positivity of finitely many polynomials with rational coefficients in $[0, 1]$.
Such a polynomial $P$ is positive in $[0, 1]$ if and only if $P(\frac12) > 0$ and $P$ has no root in $[0, 1]$,
and the number of roots in $[0, 1]$ can be computed exactly by means of Sturm's theorem.
The corresponding script (\texttt{certify.py}, based on SymPy (\cite{MeurerEtAlSymPy2017})) and the certificates are available as ancillary files.
The verification takes a few seconds for each of the certificates in Lemmata~\ref{lm:cert_main} and~\ref{lm:cert_six} below.

\begin{lem}\label{lm:cert_main}
  Let $p \defs \frac{15001}{10000}$ and let $f(\theta) = \sum_{j=0}^{10} f_j \theta^j$, $g(\theta) = \theta \sum_{j=0}^9 \hat g_j \theta^j$ and $k(\theta) = \sum_{j=0}^{10} k_j \theta^j$ with
  \begin{center}
    \footnotesize
    \begin{tabular}{rrrr@{\hspace{2.5em}}rrrr}
      \toprule
      $j$ & $f_j$ & $\hat g_j$ & $k_j$ & $j$ & $f_j$ & $\hat g_j$ & $k_j$ \\
      \midrule
      $0$ & $0.083115$ & $0.5696641885$ & $-0.008654$ & $6$ & $349.411277$ & $-1359.166904$ & $-27.471397$ \\
      $1$ & $0.694345$ & $0.630454$ & $-0.979147$ & $7$ & $-521.944464$ & $1502.634444$ & $-51.737696$ \\
      $2$ & $1.154623$ & $-6.163177$ & $3.406009$ & $8$ & $472.565643$ & $-875.256584$ & $188.474717$ \\
      $3$ & $-7.109538$ & $40.257644$ & $-19.525364$ & $9$ & $-236.639784$ & $208.356874$ & $-159.162757$ \\
      $4$ & $39.252865$ & $-211.082882$ & $42.717606$ & $10$ & $50.233564$ &  & $42.393927$ \\
      $5$ & $-146.701646$ & $699.740989$ & $-18.832583$ &  & & &  \\
      \bottomrule
    \end{tabular}
  \end{center}
  Then $(f, g, k)$ is $(3, 1, p, \muStar)$-admissible.
\end{lem}
\begin{proof}
  Clearly, $g(0) = 0$, and $\hat g_0 = f_1 - p f_0$ is chosen such that $\ell_1(0) = 0$.
  That $f > 0$ in $[0, 1]$ and that $N$ and $B$ are positive definite and $\beta > 0$ in $[0, 1]$ has been verified in exact rational arithmetic as described above.
\end{proof}

\begin{proof}[Proof of Theorem~\ref{th:main}]
  As $\frac{15001}{10000} > \frac32$, this is a direct consequence of Lemma~\ref{lm:cert_main}, Lemma~\ref{lm:pointwise}~\ref{it:pointwise:good} and Theorem~\ref{th:general}.
\end{proof}

If one is content with a slightly larger constant, polynomials of lower degree suffice.

\begin{lem}\label{lm:cert_six}
  Let $p \defs \frac{1501}{1000}$ and let $f(\theta) = \sum_{j=0}^{6} f_j \theta^j$, $g(\theta) = \theta \sum_{j=0}^5 \hat g_j \theta^j$ and $k(\theta) = \sum_{j=0}^{6} k_j \theta^j$ with
  \begin{center}
    \footnotesize
    \begin{tabular}{rrrr@{\hspace{2.5em}}rrrr}
      \toprule
      $j$ & $f_j$ & $\hat g_j$ & $k_j$ & $j$ & $f_j$ & $\hat g_j$ & $k_j$ \\
      \midrule
      $0$ & $0.0864$ & $0.5676136$ & $-0.0161$ & $4$ & $3.3777$ & $-6.8169$ & $1.5136$ \\
      $1$ & $0.6973$ & $0.3445$ & $-0.8135$ & $5$ & $-2.9139$ & $2.6909$ & $-1.9757$ \\
      $2$ & $0.7875$ & $-2.5605$ & $0.1812$ & $6$ & $1.0105$ &  & $0.5733$ \\
      $3$ & $-2.0454$ & $6.2956$ & $-0.1828$ &  & & &  \\
      \bottomrule
    \end{tabular}
  \end{center}
  Then $(f, g, k)$ is $(3, 1, p, \muSix)$-admissible.
\end{lem}
\begin{proof}
  As for Lemma~\ref{lm:cert_main}.
\end{proof}

\section{Extensions and limitations of the method}\label{sec:numerics}
The approach of Section~\ref{sec:cert} can also be applied to other values of $\tau$ (Proposition~\ref{prop:tau}) and $n$ (Proposition~\ref{prop:n}).
Moreover, we show that the method cannot yield arbitrarily small thresholds (Proposition~\ref{prop:corner}).
The values labelled `numerical' in Tables~\ref{tab:tau} and~\ref{tab:n} are approximations of the best constants attainable by the method,
obtained as in Section~\ref{sec:cert} with polynomials of degree $18$.

For $n = 3$, the threshold attainable by the method falls below $\frac13$ for all tested $\tau \ge 0.03$,
and for large $\tau$, it levels off at approximately $0.203$, close to the lower bound $\frac15$ from Proposition~\ref{prop:corner}~\ref{it:corner:one} below (see Table~\ref{tab:tau}).
Verifying admissible triples in exact arithmetic as in Section~\ref{sec:cert} yields the following result.

\begin{prop}\label{prop:tau}
  Let $(\tau, \mu_0)$ be one of the pairs
  $(0.01, 1.36)$, $(0.03, 0.33)$, $(0.05, 0.31)$, $(0.1, 0.29)$, $(0.25, 0.27)$, $(0.5, 0.24)$, $(2, 0.21)$, $(5, 0.21)$, $(10, 0.21)$, $(20, 0.21)$ and $(100, 0.21)$.
  Then, for $n = 3$, the conclusion of Theorem~\ref{th:general} holds for this $\tau$ and $\mu_0$.
\end{prop}
\begin{proof}
  For each of these pairs, we have found polynomials $f$, $g$, $k$ of degree at most $22$ with rational coefficients
  such that $(f, g, k)$ is $(3, \tau, \frac{1501}{1000}, \mu_0)$-admissible, which has been verified in exact rational arithmetic as described in Section~\ref{sec:cert}
  (the certificates are available as ancillary files).
  Hence, the statement follows from Lemma~\ref{lm:pointwise}~\ref{it:pointwise:good} and Theorem~\ref{th:general}.
\end{proof}

\begin{table}[h]
  \centering
  \setlength{\tabcolsep}{4pt}
  \begin{tabular}{lcccccccccccc}
    \toprule
    $\tau$ & $0.01$ & $0.03$ & $0.05$ & $0.1$ & $0.25$ & $0.5$ & $1$ & $2$ & $5$ & $10$ & $20$ & $100$ \\
    \midrule
    numerical & $1.355$ & $0.326$ & $0.304$ & $0.284$ & $0.258$ & $0.237$ & $0.220$ & $0.209$ & $0.204$ & $0.203$ & $0.203$ & $0.203$ \\
    verified  & $1.36$ & $0.33$ & $0.31$ & $0.29$ & $0.27$ & $0.24$ & $\muStar$ & $0.21$ & $0.21$ & $0.21$ & $0.21$ & $0.21$ \\
    \bottomrule
  \end{tabular}
  \caption{Thresholds $\mu_0 / \chi$ attainable by the method for $n = 3$ depending on $\tau$:
  numerical approximations (for $p = \frac32$ and $d = 18$) and values verified in exact arithmetic (Theorem~\ref{th:main} and Proposition~\ref{prop:tau}).}
  \label{tab:tau}
\end{table}

For $n \ge 4$ and $\tau = 1$, the method (with $p \searrow \frac n2$) yields the values in Table~\ref{tab:n},
which are still below the parabolic--elliptic threshold $\frac{n-2}{n}$ for $n \le 7$, although the gap shrinks as $n$ increases.
For $n = 8$, the value coincides with $\frac{n-2}{n} = \frac34$ up to the displayed accuracy,
and for $n \ge 9$, the values exceed $\frac{n-2}{n}$.
This is not a numerical artefact: By Proposition~\ref{prop:corner}~\ref{it:corner:high} below, for $n \ge 8$, $p \ge \frac n2$ and any $\tau > 0$, there is no $(n, \tau, p, \mu_0)$-good triple with $\mu_0 \le \frac{n-2}{n}$.
Hence, the improvement over the parabolic--elliptic threshold obtained by our method is a low-dimensional phenomenon.

\begin{prop}\label{prop:n}
  Let $(n, \mu_0)$ be one of the pairs $(4, 0.405)$, $(5, 0.535)$, $(6, 0.62)$, $(7, 0.69)$, $(8, 0.76)$, $(9, 0.83)$, $(10, 0.9)$, $(11, 0.97)$ and $(12, 1.04)$.
  Then the conclusion of Theorem~\ref{th:general} holds for $\tau = 1$.
\end{prop}
\begin{proof}
  As in the proof of Proposition~\ref{prop:tau}, it suffices to find an $(n, 1, \frac{n}{2} + \frac{1}{1000}, \mu_0)$-admissible triple for each of these pairs.
  Here, polynomials of degree at most $10$ suffice. Their admissibility has again been verified in exact rational arithmetic.
\end{proof}

\begin{table}[h]
  \centering
  \begin{tabular}{lcccccccccc}
    \toprule
    $n$ & $3$ & $4$ & $5$ & $6$ & $7$ & $8$ & $9$ & $10$ & $11$ & $12$ \\
    \midrule
    numerical        & $0.220$ & $0.400$ & $0.529$ & $0.615$ & $0.682$ & $0.750$ & $0.819$ & $0.890$ & $0.960$ & $1.032$ \\
    verified         & $\muStar$ & $0.405$ & $0.535$ & $0.62$ & $0.69$ & $0.76$ & $0.83$ & $0.9$ & $0.97$ & $1.04$ \\
    $\frac{n-2}{n}$  & $0.\ol{3}$ & $0.5$   & $0.6$   & $0.\ol{6}$ & $0.\ol{714285}$ & $0.75$ & $0.\ol{7}$ & $0.8$ & $0.\ol{81}$ & $0.8\ol{3}$ \\
    $\frac n4$       & $0.75$ & $1$ & $1.25$ & $1.5$ & $1.75$ & $2$ & $2.25$ & $2.5$ & $2.75$ & $3$ \\
    \bottomrule
  \end{tabular}
  \caption{Thresholds $\mu_0/\chi$ attainable by the method for $\tau = 1$ in several dimensions:
  numerical approximations (for $p = \frac n2$ and $d = 18$) and values verified in exact arithmetic (Theorem~\ref{th:main} and Proposition~\ref{prop:n}),
  compared to the parabolic--elliptic threshold $\frac{n-2}{n}$ and to the condition $\mu > \frac n4 \chi$ for convex domains (\cite{WinklerBoundednessHigherdimensionalParabolic2010}, \cite{JiangExplicitLogisticDamping2026}).}
  \label{tab:n}
\end{table}

Finally, we show that the method cannot yield arbitrarily small thresholds:
Already the necessary condition at $\theta = 0$ from Lemma~\ref{lm:necessary} restricts $\mu_0$, independently of $\tau$.

\begin{prop}\label{prop:corner}
  Let $n \ge 3$, $\tau > 0$, $p > 1$, $\mu_0 > 0$ and let $(F, G, K)$ be $(n, \tau, p, \mu_0)$-good.
  \begin{enumerate}
    \item\label{it:corner:one}
      Then $\mu_0 > m(n, p) \defs \frac{2(n-2)(p-1)}{n(2p-1) - 2(p-1)}$.
      In particular, $\mu_0 > \frac{(n-2)^2}{n^2 - 2n + 2}$ if $p \ge \frac n2$, that is, $\mu_0 > \frac15$ if $n = 3$ and $p \ge \frac32$.
    \item\label{it:corner:nogk}
      If $G \equiv 0$ and $K \equiv 0$, then $\mu_0 > \frac{n-1}{4} + \frac{1}{4(2p-1)}$; in particular, $\mu_0 > \frac12$ if $n = 3$.
    \item\label{it:corner:high}
      If $n \ge 8$ and $p \ge \frac n2$, then $\mu_0 > \frac{n-2}{n}$.
  \end{enumerate}
\end{prop}
\begin{proof}
  Let $f$, $g$, $k$ and $\eps$ be as in Lemma~\ref{lm:necessary}.
  As $f(0) = F(0, 1) > 0$, we may assume $f(0) = 1$ (otherwise, we multiply $F$, $G$ and $K$ by $\frac1{f(0)}$).
  We set $y \defs f'(0)$ and $z \defs k(0)$.
  As $g(0) = 0$ and $\ell_1(0) = 0$, we have $g'(0) = p + y - \frac{2p}{\tau}$, hence $\hu_2(0) = -\frac{2p}{\tau}$ and $\hu_3(0) = (p-1) g'(0)$,
  so that the lower right $3 \times 3$ block of $N(0)$ is given by
  \begin{align*}
    M \defs
    \begin{pmatrix}
      \frac{2p(2p-1)}{\tau} & -p z & \frac p\tau - (p-1) \big(p + y - \frac{2p}{\tau}\big) \\
      \cdot & \frac{1}{n-1} \big( \frac{2p}{\tau} - (n-2) z \big) & \frac p\tau \\
      \cdot & \cdot & \mu_0 (p + y)
    \end{pmatrix}
  \end{align*}
  and only depends on $(y, z)$ (the values $f''(0)$, $g''(0)$ and $k'(0)$ only enter the first row of $N(0)$).
  By Lemma~\ref{lm:necessary}, $M - \eps \operatorname{diag}(1, \frac1{n-1}, 0)$ is positive semidefinite.
  Moreover, for all symmetric $W \in \R^{3 \times 3}$,
  \begin{align}\label{eq:corner:trace}
    \tr(WM)
    &= \big( \mu_0 W_{33} - 2(p-1) W_{13} \big) (p + y) - \Big( 2p W_{12} + \frac{n-2}{n-1} W_{22} \Big) z \notag \\
    &\pe + \frac{2p}{\tau} \Big( (2p-1) (W_{11} + W_{13}) + \frac{W_{22}}{n-1} + W_{23} \Big).
  \end{align}

  \ref{it:corner:one}
  Let $a_1 \defs \frac{\mu_0}{2(p-1)}$, $a_2 \defs -\frac{2p(n-1)}{n-2} a_1$ and $\eta \defs (a_1, a_2, 1)$.
  For $W \defs \eta^T \eta$, the coefficients of $p + y$ and $z$ in \eqref{eq:corner:trace} vanish, so that
  \begin{align*}
    \eta M \eta^T
    = \tr(WM)
    &= \frac{2p}{\tau} \Big( (2p-1) (a_1^2 + a_1) + \frac{a_2^2}{n-1} + a_2 \Big) \\
    &= \frac{2p a_1}{\tau} \Big( \Big( 2p - 1 + \frac{4p^2(n-1)}{(n-2)^2} \Big) a_1 + 2p - 1 - \frac{2p(n-1)}{n-2} \Big) \\
    &= \frac{2p (n + 2p - 2) a_1}{\tau (n-2)^2} \Big( \big( n(2p-1) - 2(p-1) \big) a_1 - (n-2) \Big).
  \end{align*}
  As $\eta M \eta^T \ge \eps (a_1^2 + \frac{a_2^2}{n-1}) > 0$, we conclude $\mu_0 = 2(p-1) a_1 > m(n, p)$.
  As $m(n, \cdot)$ is increasing, $p \ge \frac n2$ implies $\mu_0 > m(n, \frac n2) = \frac{(n-2)^2}{n^2 - 2n + 2}$, which equals $\frac15$ for $n = 3$.

  \ref{it:corner:nogk}
  If $G \equiv 0$ and $K \equiv 0$, then $z = k(0) = 0$ and $g'(0) = 0$, that is, $p + y = \frac{2p}{\tau}$, and hence
  \begin{align*}
    M = \frac p\tau
    \begin{pmatrix}
      2(2p-1) & 0 & 1 \\
      0 & \frac{2}{n-1} & 1 \\
      1 & 1 & 2 \mu_0
    \end{pmatrix}.
  \end{align*}
  As the Schur complement of the upper left $2 \times 2$ block in the positive semidefinite matrix $M - \eps \operatorname{diag}(1, \frac1{n-1}, 0)$ is nonnegative,
  we have $2 \mu_0 > \frac{1}{2(2p-1)} + \frac{n-1}{2}$, that is, $\mu_0 > \frac{n-1}{4} + \frac{1}{4(2p-1)}$.

  \ref{it:corner:high}
  Let $n \ge 8$, $p \ge \frac n2$ and $\mu_\star \defs \frac{n-2}{n}$.
  By a duality argument for the linear matrix inequality $M - \eps \operatorname{diag}(1, \frac1{n-1}, 0) \ge 0$ in the unknowns $(y, z)$,
  it suffices to find a positive semidefinite matrix $W \in \R^{3 \times 3}$ with $W_{11}, W_{22} > 0$ and $W_{33} = 1$
  such that for $\mu_0 = \mu_\star$, the coefficients of $p + y$ and $z$ in \eqref{eq:corner:trace} vanish and the remaining term is nonpositive:
  As $p + y = F_u(0, 1) \ge 0$ (by \eqref{eq:good} with $X = 0$ and $H = 0$ and by continuity), we then have $\tr(WM) \le 0$ for all $\mu_0 \le \mu_\star$,
  while the positive semidefiniteness of $W$ and $M - \eps \operatorname{diag}(1, \frac1{n-1}, 0)$ implies $\tr(WM) \ge \eps (W_{11} + \frac{W_{22}}{n-1}) > 0$.
  An explicit matrix $W$ (of rank $2$, with entries rational in $n$ and $p$) is given in the ancillary file \texttt{corner\_bound.py},
  where the required properties are checked by computer algebra. They have also been verified in Lean (see Section~\ref{sec:lean}).
\end{proof}

\section{Formal verification in Lean}\label{sec:lean}
All statements about good and admissible triples used for our main results have additionally been formalised in the proof assistant Lean~4 (\cite{deMouraUllrichLean4Theorem2021}) using the library Mathlib (\cite{mathlibCommunityLeanMathematicalLibrary2020}).
This includes
\begin{itemize}
  \item the definitions of $(n, \tau, p, \mu_0)$-good triples (Definition~\ref{def:good}, including the quadratic polynomial \eqref{eq:J}) and of admissible triples (Definition~\ref{def:admissible});
  \item Proposition~\ref{prop:simple} and its variant with $K \equiv 0$ at the end of Section~\ref{sec:simple} (with the explicit choice $p = \frac{151}{100}$);
  \item Lemma~\ref{lm:pointwise} for all $n \ge 3$;
  \item the admissibility of the triples in Lemmata~\ref{lm:cert_main} and~\ref{lm:cert_six} and of those underlying Propositions~\ref{prop:tau} and~\ref{prop:n},
    checked by the Lean kernel (again by Sylvester's criterion, but with a positivity test for polynomials that is much simpler to formalise than Sturm's theorem:
    All Bernstein coefficients are positive on each interval of a dyadic subdivision of $[0, 1]$, which is computed beforehand by a script;
    in particular, this check is independent of the one in Section~\ref{sec:cert});
  \item consequently, for $(n, \tau, \mu_0) = (3, 1, \muStar)$ and for each pair in Propositions~\ref{prop:tau} and~\ref{prop:n},
    the existence of $p > \frac n2$ and an $(n, \tau, p, \mu_0)$-good triple, which implies boundedness by Theorem~\ref{th:general};
  \item Lemma~\ref{lm:necessary} and Proposition~\ref{prop:corner} for triples of the form \eqref{eq:FGK} with polynomials $f$, $g$, $k$ satisfying $g(0) = \ell_1(0) = 0$
    (including the properties of the matrix $W$ used for Proposition~\ref{prop:corner}~\ref{it:corner:high}).
\end{itemize}
The proofs only rely on the standard axioms of Lean and Mathlib.
In particular, no code is executed outside the kernel.
The statements of Theorem~\ref{th:main} and Propositions~\ref{prop:tau} and~\ref{prop:n} (in the form of the penultimate item) are collected, together with all definitions they need,
in a separate file which only imports Mathlib, so that they can be compared with the definitions in this article.
Not formalised are the PDE part of the argument, that is, Sections~\ref{sec:prelim} and~\ref{sec:identity} (in particular, the identities in Lemmata~\ref{lm:identity0}--\ref{lm:identity} and Theorem~\ref{th:general}),
Lemma~\ref{lm:simple} (for the triples of Section~\ref{sec:simple}, \eqref{eq:good} is instead verified directly for $p = \frac{151}{100}$),
Lemma~\ref{lm:necessary} and Proposition~\ref{prop:corner} for general good triples, and the numerical search for the certificates (which is not part of the proofs).

\section*{Code availability}
The code and data accompanying this article are available in the repository \url{https://github.com/mariofuest/parabolicity-helps} and as ancillary files of the arXiv version of this article.
They consist of the following parts (with all Python scripts in the directory \texttt{python}):
\begingroup\sloppy
\begin{itemize}
  \item all certificates mentioned in Sections~\ref{sec:cert} and~\ref{sec:numerics} (directory \texttt{certificates});
  \item the scripts for the exact verification of the certificates (\texttt{certify.py}) and of the computations in Section~\ref{sec:simple} (\texttt{hand\_proof.py});
  \item independent numerical checks with the full expression \eqref{eq:J} (\texttt{pointwise.py}, \texttt{check\_hand.py}, \texttt{crosscheck\_cert.py});
  \item the matrix $W$ in the proof of Proposition~\ref{prop:corner}~\ref{it:corner:high} and the verification of its properties (\texttt{corner\_bound.py});
  \item the semidefinite programs used to find the certificates (\texttt{faithful.py}, \texttt{cert\_target.py}, \texttt{family\_faithful.py}, \texttt{find\_hand.py})
    and the script rounding their solutions to rational certificates (\texttt{round\_check.py});
  \item the Lean formalisation described in Section~\ref{sec:lean} (directory \texttt{lean}).
\end{itemize}
\endgroup

\section*{Use of artificial intelligence}
Throughout the project, the author used Claude Opus 5.5 and 5.6 (Anthropic) as a research and programming assistant:
for developing the approach in discussions with the author (in particular, the ansatz for the functional and the use of the identities in Section~\ref{sec:identity}),
for writing the code for the semidefinite programs and the exact verification of the certificates (Section~\ref{sec:cert}) as well as the Lean formalisation (Section~\ref{sec:lean}),
for literature searches,
and for drafting the manuscript.
The author has reviewed and edited the manuscript and has checked all mathematical arguments in it, the script verifying the certificates (\texttt{certify.py}),
and the definitions and statements of the Lean formalisation (\texttt{Challenge.lean}).
The author takes full responsibility for the content of the publication.

\footnotesize
\makeatletter
\providecommand*{\href}[2]{#2}
\@ifundefined{biblabellink@orig}{\let\biblabellink@orig\@biblabel}{}
\gdef\biblabellink@url{}
\providecommand*{\biblabellink}[1]{\gdef\biblabellink@url{#1}}
\def\@biblabel#1{\ifx\biblabellink@url\@empty\biblabellink@orig{#1}\else\href{\biblabellink@url}{\biblabellink@orig{#1}}\fi}
\makeatother

\end{document}